\documentclass[a4paper,12pt,reqno]{amsart}

\usepackage{amssymb,amsmath,amsthm}
\usepackage{esint,hyperref}
\usepackage{tikz}
\usetikzlibrary{decorations.pathreplacing}
\hypersetup{hidelinks}

\numberwithin{equation}{section}
\allowdisplaybreaks
\newcommand{\dd}{\mathop{}\!\mathrm{d}}

\newcommand{\Ric}{\operatorname{Ric}}
\newcommand{\Sec}{\operatorname{Sec}}
\newcommand{\II}{\operatorname{II}}
\newcommand{\tr}{\operatorname{tr}}

\newtheorem{thm}{Theorem}[section]

\newtheorem{prop}[thm]{Proposition}
\newtheorem{lem}[thm]{Lemma}

\newtheorem{cor}[thm]{Corollary}
\theoremstyle{definition}
\newtheorem{defn}[thm]{Definition}
\theoremstyle{definition}
\newtheorem*{question}{Question}
\theoremstyle{plain}

\usepackage{graphicx}

\title[Relative isoperimetric comparison]{Isoperimetric comparison for
$3$-manifolds with nonnegative Ricci curvature and uniformly convex boundary}

\author{Chao Xia}
\address{(C.X.) School of Mathematical Sciences,
Xiamen University, 361005, Xiamen, P.~R.~China}
\email{chaoxia@xmu.edu.cn}
\thanks{C.X. is supported by NSFC (Grant No. 12271449, 12671069, 12526203, 12526102) and the Natural Science Foundation of Fujian Province of China (Grant No. 2024J011008).}

\author{Jincong Zheng}
\address{(J.Z.) School of Mathematical Sciences,
Xiamen University, 361005, Xiamen, P.~R.~China}
\email{zhengjincong@stu.xmu.edu.cn}

\date{}

\begin{document}

\begin{abstract}
We establish a sharp relative isoperimetric comparison for a compact $3$-manifold with nonnegative Ricci curvature and uniformly convex boundary.
We prove that its normalized relative isoperimetric profile is bounded
below by that of a Euclidean ball, together with the rigidity.
\end{abstract}

\maketitle

\section{Introduction}\label{sec:introduction}

The L\'evy--Gromov isoperimetric inequality \cite{Gr} gives a sharp comparison between the normalized isoperimetric profile of a closed
Riemannian $n$-manifold with $\Ric\ge n-1$, with that of the unit
sphere as the model. Bakry-Ledoux \cite{BakryLedoux} establishes a sharp comparison for $CD(n-1, \infty)$ weighted manifolds with the Gaussian space as the model. see also \cite{MorganDensity}. Milman \cite{Milman} extends the results of the Levy-Gromov and Bakry-Ledoux isoperimetric comparison to a wide class of weighted Riemannian manifolds with finite measure and Ricci curvature lower bound. These results have been generalized to $RCD$ metric measure space with finite measure by Cavalletti-Mondino \cite{CavallettiMondino} and Ambrosio-Mondino \cite{AmbrosioMondino}. We refer to \cite{Milman, CavallettiMondino} for a detailed account for these results. %Further L\'evy--Gromov-type isoperimetric comparisons with other
%models can be found in
%\cite{BakryLedoux,MorganDensity,MorganLevyGromov,Milman,
%,AmbrosioMondino}.

Existing isoperimetric comparison theorems apply to manifolds with convex boundary, but their model profiles depend on curvature, dimension and diameter, without explicitly incorporating a positive lower bound on boundary convexity. Can uniform convexity of the boundary yield a sharper relative isoperimetric comparison? This is the problem we want to study in this paper.  %This motivates
%the question of whether a L\'evy--Gromov-type isoperimetric comparison
%also holds with a model whose boundary is uniformly
%convex boundary.

%Bayle--Rosales \cite{BayleRosales} established a corresponding isoperimetric 
%comparison with the unit hemisphere for compact manifolds
%with convex boundary. Also the 
%The unit hemisphere has totally geodesic boundary. This motivates
%the question of whether a L\'evy--Gromov-type isoperimetric comparison
%also holds with a model whose boundary is uniformly
%convex boundary.
%To our knowledge, this question was first formulated in
%\cite{XiaZheng}.

For manifolds with nonnegative Ricci curvature and uniformly convex boundary, the natural candidate model is the Euclidean unit ball. 
Let $M$ be a smooth, complete, connected Riemannian
$n$-manifold with nonempty smooth boundary.
Let $|\cdot|$ denote Riemannian measure in the dimension
of the set under consideration.
We normalize the boundary condition as
$\II\ge g|_{T\partial M}$, where $\II$ is computed with
respect to the outward unit normal.
Yan--Zhu \cite{YanZhu} proved that complete manifolds
satisfying these conditions are compact, confirming
a conjecture of M.~Li \cite{Li}; the case of nonnegative
sectional curvature was treated earlier by Ge--Li
\cite{GeLi}. Under the same assumptions as in Yan--Zhu's theorem,
Wang \cite{Wang} had earlier conjectured that
$|\partial M|\le|\mathbb{S}^{n-1}|$. Together with Ros's inequality
\cite{Ros}, this conjecture would imply
$|M|\le|\mathbb{B}^n|$, giving a Bishop-type volume comparison
with the Euclidean unit ball as the model. Wang \cite{Wang} proved the area and volume comparison for $n=3$.
In this paper, we are interested in the problem of isoperimetric comparison in such manifolds.
\begin{defn}[Relative isoperimetric profile]
\label{def:profile}
For $0\le a\le|M|$, set
\begin{equation}\label{eq:profile}
 I_M(a)=\inf\left\{
 |\partial^*E\cap\operatorname{int}M|:
 E\subset M\text{ has finite perimeter},\ |E|=a
 \right\},
\end{equation}
where $\partial^*E$ is the reduced boundary of $E$.
The normalized relative isoperimetric profile is defined by
\begin{equation}\label{eq:normalized-profile}
 h_M(t)=\frac{I_M(t|M|)}{|M|},\qquad 0\le t\le1.
\end{equation}
\end{defn}
The relative isoperimetric interfaces in $\mathbb{B}^n$
are spherical caps meeting the boundary orthogonally,
or equatorial balls, due to Burago-Mazja \cite{BM,Ritore}.
Its profile can therefore be computed explicitly.
Motivated by the Levy-Gromov isoperimetric comparison theorem, in our previous paper \cite{XiaZheng}, we have posed the following question.
\begin{question}
Let $(M^n,g)$, $n\ge2$, be a compact connected Riemannian
manifold with smooth boundary. Suppose that
\[
 \Ric_M\ge0,\qquad \II_{\partial M}\ge g|_{T\partial M},
\]
where $\II$ is the second fundamental form of $\partial M$ with respect
to its outward unit normal. 
%where $\II$ is computed with respect to the outward unit normal. 
Is it true that
\[
 h_M(t)\ge h_{\mathbb{B}^n}(t),\qquad 0\le t\le1?
\]
Moreover, if equality holds for
some $t\in(0,1)$, must $M$ be isometric to $\mathbb{B}^n$?
\end{question}

In \cite{XiaZheng}, we answer this question affirmatively for surface case, i.e. $n=2$. In this paper, we establish the comparison for $n=3$. 
\begin{thm}\label{thm:main}
Let $(M^3,g)$ be a smooth, compact, connected Riemannian manifold
with nonempty smooth boundary. Suppose that
\[
 \Ric_M\ge0,\qquad \II_{\partial M}\ge g|_{T\partial M},
\]
Then 
\[
 h_M(t)\ge h_{\mathbb{B}^3}(t),\qquad 0\le t\le1,
\]

Moreover, equality holds for some $t\in(0,1)$ if and only if
$M$ is isometric to $\mathbb{B}^3$.
\end{thm}
The direct computations in Proposition~\ref{prop:ball-model} show that
$h_{\mathbb{B}^3}(t)/{t}$ attains its unique minimum
on $(0,1/2]$ at $t=1/2$.
Together with Theorem~\ref{thm:main}, this yields a sharp lower bound for the relative Cheeger constant for such manifolds.

\begin{cor}
Under the same hypotheses with Theorem~\ref{thm:main}, we have 
$$
\inf_{\substack{0<|E|\le |M|/2}}
 \frac{P(E;\operatorname{int}M)}{|E|}
 \ge \frac{3}{2},
$$
where the infimum is taken over sets of finite perimeter. Moreover, equality holds for some $E$ if and only if $M$ is isometric to $\mathbb{B}^3$ and $E$ is a half-ball  up to a set of measure zero.
\begin{proof}
    Writing $|E|=t|M|$ and applying Theorem~\ref{thm:main}
and Proposition~\ref{prop:ball-model}, we obtain
    $$
    \frac{P(E;\operatorname{int}M)}{|E|}\ge\frac{h_M(t)}{t}\ge\frac{h_{\mathbb{B}^3}(t)}{t}\ge\frac{h_{\mathbb{B}^3}(\frac{1}{2})}{1/2}=\frac{3}{2}.
    $$
    If equality holds, the rigidity in Theorem~\ref{thm:main}
implies that $M$ is isometric to $\mathbb{B}^3$.
Moreover, equality in the above inequalities implies that
$E$ is an isoperimetric region with $t=\frac{1}{2}$.
By the classification of isoperimetric regions in
$\mathbb{B}^3$ \cite[Theorem~9.26]{Ritore},
$E$ must be a half-ball.
\end{proof}
\end{cor}
Gromov's original proof for Levy-Gromov's inequality uses 
Heintze--Karcher comparison \cite{HK} for normal exponential map from an isoperimetric hypersurface, while Bayle \cite{Ba}
gave another proof using a differential inequality for
the isoperimetric profile. Both methods have in common that they depends on variations with constant normal speed, which are exactly the flow speed for isoperimetric interfaces in $\mathbb{S}^n$. 
However, the normal flow speed of isoperimetric interfaces in $\mathbb{B}^n$, which are spherical caps that meet $\mathbb{S}^{n-1}=\partial\mathbb{B}^n$ orthogonally, is not a constant. As a consequence, the isoperimetric profile does not simply satisfy an ordinary differential inequality. 

Next we discuss the proof idea for Theorem \ref{thm:main}. Our proof develops the differential comparison approach to the
isoperimetric profile. The main challenge is to convert the quantitative boundary
convexity into a sharp comparison with the
Euclidean ball.

We argue at a point $t_0\in(0,1)$ where
$h_M-h_{\mathbb{B}^3}$ attains a nonpositive global minimum.
Although the isoperimetric profile need not be smooth, variations of an
isoperimetric region provide smooth upper support functions.
The first variation identifies the mean curvature of its interface
$\Sigma$ with that of the model interface, while the second variation gives
\[
H=h_{\mathbb{B}^3}'(t_0),
\qquad
|M|Q_\Sigma(u)\ge h_{\mathbb{B}^3}''(t_0)
\quad\text{whenever}\quad
\int_\Sigma u\,dA=1.
\]
The proof then turns on two geometric difficulties.

The first is that an isoperimetric interface may lie entirely in the
interior, see Appendix~A, in which we construct
examples with positive sectional curvature and uniformly convex boundary
for which every half-volume isoperimetric interface is closed.
Consequently, boundary contact cannot be established for arbitrary
isoperimetric regions. We instead prove that closed interfaces are
excluded at the particular volume fractions where the profile difference
attains a nonpositive global minimum. At such a point, the model
identities and the ambient volume--boundary area inequality yield
the strict Willmore upper bound
\[
\mathcal{W}(\Sigma)
:=\frac14\int_\Sigma H^2\,dA
<\frac{|\partial M|}{2}.
\]
We obtain a contradiction by relating the closed interface to the
ambient boundary and establishing the reverse inequality.

The key geometric construction follows minimizing outward normal
geodesics from $\Sigma$ to their first intersection with $\partial M$.
Heintze--Karcher comparison controls the Jacobian of this map, while a
boundary divergence inequality incorporates the lower bound on the
second fundamental form. Semiconcavity of the distance function allows
this inequality to be used across its singular set.
A further difficulty is to control the shifted distance $d_E+2/H$
from below on $\partial M$. Here the global minimum condition plays an
essential role: it gives a lower bound for the growth of outer
neighborhoods of $E$, complementing the Heintze--Karcher upper bound.
Combined with a diameter estimate obtained from the second variation
and a volume comparison argument on the metric double of $M$, this
prevents the shifted distance from becoming too small.
These ingredients yield the required Willmore lower bound and hence
force boundary contact.

The second difficulty is to construct sharp normal speeds on a 
free-boundary isoperimetric interface. The model interfaces move with a nonconstant
normal speed, and the arc-length parametrization available in dimension
two has no direct counterpart for surfaces. Our starting observation is
that the model speed becomes affine in an inner-parallel area coordinate.
For a general interface, we introduce
\[
d(x)=\operatorname{dist}_\Sigma(x,\partial\Sigma),
\qquad
Y(x)=\bigl|\{z\in\Sigma:d(z)>d(x)\}\bigr|.
\]
This coordinate satisfies
\[
\int_\Sigma \psi(Y)\,dA
=\int_0^{|\Sigma|}\psi(y)\,dy,
\]
allowing us to construct normalized speeds of the form
\[
u(x)=\frac1{|\Sigma|}
F\!\left(\frac{Y(x)}{|\Sigma|}\right),
\qquad
\int_0^1 F(z)\,dz=1.
\]
Inner-parallel estimates control their Dirichlet energy.
Crucially, the Gauss equation allows the resulting intrinsic curvature
terms to be combined with the potential term in the second variation,
without assuming that the interface itself has nonnegative Gaussian
curvature. This is the place where we can only handle the $3$-dimensional case.

A direct transplantation of the model speed is nevertheless insufficient,
because a general interface need not satisfy the model relation between
boundary length and area. We therefore adapt the test functions to this
ratio, using optimized affine functions, localized perturbations, and
power functions in different regimes. This produces the sharp estimate
\[
|\Sigma|
\inf_{\substack{
                 \int_\Sigma u\,dA=1}}
Q_\Sigma(u)
\le
h_{\mathbb{B}^3}(t_0)\,h_{\mathbb{B}^3}''(t_0).
\]
Together with the inequality supplied by the upper support function and
the strict concavity of the model profile, this excludes a negative
minimum. 

Finally, we make remarks for higher dimensions $n\ge 4$. A similar method as in this paper may work to exclude closed isoperimetric
interfaces at global profile contact points. However, a sharp estimate for the second-variation quadratic form
on free boundary isoperimetric interfaces at global profile contact points
remains to be established. Thus, the question
above remains open in dimensions $n\ge4$.

\

The paper is organized as follows.
In Section~\ref{sec:preliminaries}, we collect some basic
properties of $M$ and its isoperimetric regions.
In Section~\ref{sec:model}, we study the relative
isoperimetric profile of $\mathbb{B}^3$ and the normal
speed of the model interfaces.
In Section~\ref{sec:second-variation}, we use the inner-parallel area
coordinate to construct test functions and establish
sharp second variation estimates.
In Section~\ref{sec:closed-interface-exclusion}, we rule out closed
interfaces at a nonpositive global minimum of the profile difference.
In Section~\ref{sec:main-proof}, we prove Theorem~\ref{thm:main}.
In Appendix~\ref{app:interior-interface}, we provide an example
of an interior closed isoperimetric interface.

\

\noindent\textbf{Disclosure on AI assistance.}
%The main ideas of this paper were developed by the authors, building on the work of Bayle--Rosales \cite{BayleRosales}. 
The authors formulated the problem and initiated this project. A publicly available large language model (LLM) was used for proof exploration, literature search, and editing help. The manuscript was written entirely by the authors. The authors take full responsibility for the paper.

\

\section{Preliminaries}\label{sec:preliminaries}

We collect some standard geometric properties of $M$ and basic facts
about its isoperimetric regions. Throughout this section, let $(M^3,g)$
be a complete Riemannian manifold with smooth boundary satisfying
\[
 \Ric_M\ge0,\qquad
 \II_{\partial M}\ge g|_{T\partial M},
\]

\begin{lem}\label{lem:geometry-three}
The manifold $M$ is compact and diffeomorphic to the closed ball, and
\begin{equation}\label{eq:geometry-volume-area}
 3|M|\le|\partial M|\le4\pi.
\end{equation}
Moreover, $|M|=4\pi/3$ if and only if $M$ is isometric
to the Euclidean unit ball.

%If, in addition, $\Sec_M\ge0$, then $K_{\partial M}\ge1$,
%where $K_{\partial M}$ denotes the Gaussian curvature
%of the induced metric on $\partial M$.
\end{lem}

\begin{proof}
By the compactness theorem of Yan--Zhu
\cite[Theorem~1.2]{YanZhu}, $M$ is compact.
Since $\II\ge g|_{T\partial M}$, the boundary is strictly
convex. By \cite[Theorem~2.11(b)]{FraserLi}, $M$ is
diffeomorphic to the closed three-dimensional ball.

Wang's comparison theorem \cite[Theorem~7]{Wang} gives
\[
 |\partial M|\le4\pi,\qquad |M|\le\frac{4\pi}{3},
\]
with equality in either inequality if and only if
$M$ is isometric to the Euclidean unit ball.

Let $H=\tr\II$ denote the mean
curvature of $\partial M$. The boundary condition gives
$H\ge 2$. The Heintze--Karcher inequality
\cite[Theorem~1]{Ros} yields
\[
 3|M|
 \le\int_{\partial M}\frac2{ H}\,\dd\sigma
 \le|\partial M|.
\]

%Finally, if $\Sec_M\ge0$, the Gauss equation gives
%\begin{equation}\label{eq:boundary-gauss-curvature}
% K_{\partial M}
% =\Sec_M(T\partial M)+\det\II
% \ge1.
%\end{equation}
\end{proof}

\begin{prop}\label{prop:regularity}For every $0<a<|M|$, the infimum in
\eqref{eq:profile} is attained. If $E$ is an isoperimetric region, then
\[
 \Sigma=\overline{\partial^*E\cap\operatorname{int}M}
\]
is a smooth, compact, embedded surface, smooth up to its boundary, and
\[
 |E|=a,\qquad |\Sigma|=I_M(a).
\]
It has constant mean curvature with respect to the normal pointing out
of $E$, and meets $\partial M$ orthogonally along $\partial\Sigma$.
The profile $h_M$ is continuous on $[0,1]$, positive on $(0,1)$, and
\[
 h_M(t)=h_M(1-t).
\]
If, in addition, $\Ric_M\ge0$ and $\II>0$ on $\partial M$, then any
isoperimetric interface $\Sigma$ with nonempty boundary is connected.
\end{prop}

\begin{proof}
See \cite[Proposition~2.3 and Remark~3.8]{BayleRosales}.
The connectedness follows from \cite[Theorem~9.17(2)]{Ritore}.
\end{proof}

Let $N$ be the outward unit normal to $\Sigma$ respect to $E$, let $\nu$ be
the outward unit normal respect to $\partial M$, and let $\eta$ be the outward
unit conormal to $\partial\Sigma$ in $\Sigma$. We set
\[
 \II(X,Y)=\langle\nabla_X\nu,Y\rangle,
 \qquad
 A_\Sigma(X,Y)=\langle\nabla_X N,Y\rangle,
 \qquad
 H=\tr A_\Sigma=2k.
\]
$\Sigma$ is free-boundary surface is equality to $\eta=\nu$ on $\partial\Sigma$.
Write $K_\Sigma$ for the intrinsic Gaussian curvature of $\Sigma$.
For a unit tangent $X\in T(\partial\Sigma)$ , set
\[
 k_g=\langle\nabla_X^\Sigma\eta,X\rangle.
\]
The measures on $\Sigma$ and $\partial\Sigma$ are denoted by $\dd\mu$
and $\dd\sigma$, respectively.

\begin{prop}\label{prop:variation}
Let $E$ be a smooth region. Assume $\Sigma$ is free-boundary and has constant
mean curvature $H$. For any
$u\in C^\infty(\Sigma)$, there is a smooth vector field $X$ on $M$, such that $X=uN$ on $\Sigma$. Let $\varphi_\tau$
be its local flow, and set $E_\tau=\varphi_\tau(E)$ and
$\Sigma_\tau=\varphi_\tau(\Sigma)$. Then
\[
 \left.\frac{\dd}{\dd\tau}|E_\tau|\right|_{\tau=0}
 =\int_\Sigma u\,\dd\mu,
 \qquad
 \left.\frac{\dd}{\dd\tau}|\Sigma_\tau|\right|_{\tau=0}
 =H\int_\Sigma u\,\dd\mu.
\]
Define
\begin{equation}\label{eq:Q}
 \begin{aligned}
 Q(u)
 &:={\left.\frac{\dd^2}{\dd\tau^2}|\Sigma_\tau|\right|_{\tau=0}}
 -H{\left.\frac{\dd^2}{\dd\tau^2}|E_\tau|\right|_{\tau=0}}\\
 &=\int_\Sigma\left(
 |\nabla_\Sigma u|^2
 -\bigl(|A_\Sigma|^2+\Ric_M(N,N)\bigr)u^2
 \right)\dd\mu
 -\int_{\partial\Sigma}\II(N,N)u^2\,\dd\sigma.
 \end{aligned}
\end{equation}If $\int_\Sigma u\,\dd\mu=1$, then, using the volume $V=|E_\tau|$ as parameter for the area
$A(V)=|\Sigma_\tau|$, we have
\[
 \left.\frac{\dd A}{\dd V}\right|_{V=|E|}=H,
 \qquad
 \left.\frac{\dd^2 A}{\dd V^2}\right|_{V=|E|}=Q(u).
\]
If $E$ is isoperimetric, then
\[
 \int_\Sigma u\,\dd\mu=0\quad\Longrightarrow\quad Q(u)\ge0.
\]
\end{prop}

\begin{proof}
See \cite[Chapter~9, Theorems~9.7--9.8]{Ritore}.
\end{proof}

\begin{prop}[Upper support functions]\label{lem:upper-support}
Let $E$ be an isoperimetric region with $|E|=t_0|M|$,
where $0<t_0<1$. For every $u\in C^\infty(\Sigma)$ with
$\int_\Sigma u\,\dd\mu=1$, there is a smooth function $\widehat h_M$
near $t_0$ such that
\begin{equation}\label{eq:upper-support}
 \begin{gathered}
 \widehat h_M(t)\ge h_M(t),\qquad
 \widehat h_M(t_0)=h_M(t_0),\\
 \widehat h_M'(t_0)=2k,
 \qquad \widehat h_M''(t_0)=|M|Q(u).
 \end{gathered}
\end{equation}
If $h_M-h_{\mathbb{B}^3}$ has a local minimum at $t_0$, then
\[
 2k=h_{\mathbb{B}^3}'(t_0),\qquad
 |M|Q(u)\ge h_{\mathbb{B}^3}''(t_0).
\]
\end{prop}

\begin{proof}
See \cite[proof of Theorem~3.2]{BayleRosales}.
\end{proof}

\section{The isoperimetric profile of the model space
\texorpdfstring{$\mathbb{B}^3$}{B3}}\label{sec:model}

For $k>0$, let $E_k\subset\mathbb{B}^3$ be the smaller region bounded
by $\partial\mathbb{B}^3$ and a spherical cap of radius $1/k$ meeting
$\partial\mathbb{B}^3$ orthogonally. Let $E_0$ be a half-ball, and let
$\Sigma_k$ be the relative interface of $E_k$. The normal points out of
$E_k$, so $H=2k$. By \cite[Theorem~9.26]{Ritore}, the regions $E_k$,
$k\ge0$, and their complements are precisely the relative
isoperimetric regions in $\mathbb{B}^3$, up to rotations.

\begin{figure}[htbp]
\centering
\begin{tikzpicture}[scale=2.4, font=\small, line cap=round, line join=round]
 \definecolor{modelblue}{HTML}{0072B2}
 \definecolor{modelgray}{HTML}{4B535B}
 \definecolor{modelshade}{HTML}{FFF0D5}
 \pgfmathsetmacro{\capradius}{1/1.35}
 \pgfmathsetmacro{\centerd}{sqrt(1+\capradius*\capradius)}
 \pgfmathsetmacro{\capangle}{atan(1.35)}
 \pgfmathsetmacro{\capstart}{180-\capangle}
 \pgfmathsetmacro{\capend}{180+\capangle}
 \pgfmathsetmacro{\px}{1/\centerd}
 \pgfmathsetmacro{\py}{\capradius/\centerd}
 \def\marksize{0.065}
 \coordinate (O) at (0,0);
 \coordinate (C) at (\centerd,0);
 \coordinate (P) at (\px,\py);
 \coordinate (Pm) at (\px,-\py);
 \begin{scope}
  \clip (O) circle[radius=1];
  \fill[modelshade] (C) circle[radius=\capradius];
 \end{scope}
 \draw[gray!55,dashed,line width=0.5pt] (C) circle[radius=\capradius];
 \draw[modelgray,line width=0.8pt] (O) circle[radius=1];
 \draw[gray!70,dashed,line width=0.45pt] (-0.12,0)--({\centerd+0.12},0);
 \draw[modelgray,line width=0.55pt] (O)--(P);
 \draw[modelgray,line width=0.55pt] (C)--(P);
 \draw[modelgray,line width=0.45pt,decorate,
  decoration={brace,amplitude=3.5pt,raise=2pt}]
  (O)--(P);
 \node[modelgray] at
  ({\px/2-0.17*\py},{\py/2+0.17*\px}) {$1$};
 \draw[modelgray,line width=0.45pt,decorate,
  decoration={brace,amplitude=3.5pt,raise=2pt}]
  (P)--(C);
 \node[modelgray] at
  ({(\px+\centerd)/2+0.22*\py/\capradius},
   {\py/2+0.22*(\centerd-\px)/\capradius}) {$1/k$};
 \draw[gray!70,dashed,line width=0.45pt] (C)--(Pm);
 \draw[modelblue,line width=1.2pt]
  (P) arc[start angle=\capstart,end angle=\capend,radius=\capradius];
 \draw[modelgray,line width=0.5pt]
  ({\px-\marksize*\px},{\py-\marksize*\py})
  --({\px-\marksize*\px+\marksize*(\centerd-\px)/\capradius},
     {\py-\marksize*\py-\marksize*\py/\capradius})
  --({\px+\marksize*(\centerd-\px)/\capradius},
     {\py-\marksize*\py/\capradius});
 \draw[modelblue,line width=0.65pt]
  ({\centerd+0.23*cos(\capstart)},{0.23*sin(\capstart)})
  arc[start angle=\capstart,end angle=180,radius=0.23];
 \node[modelblue] at
  ({\centerd-0.14*cos(\capangle/2)},{0.14*sin(\capangle/2)}) {$\varphi$};
 \node[modelblue,anchor=east,inner sep=1pt] at (0.44,-0.23) {$\Sigma_k$};
 \draw[modelblue,line width=0.4pt,->]
  ({\centerd-sqrt(\capradius*\capradius-0.23*0.23)},-0.23)--(0.46,-0.23);
 \node at (0.83,-0.17) {$E_k$};
 \node[modelgray,above left] at (-0.53,0.85) {$\partial\mathbb{B}^3$};
 \foreach \point in {O,C,P,Pm}
  \fill[modelgray] (\point) circle[radius=0.012];
 \node[below,modelgray] at (O) {$O$};
 \node[below right,modelgray] at (C) {$C$};
\end{tikzpicture}
\caption{The model region $E_k$ for $k>0$, with interface $\Sigma_k$ in blue.
The centers of the unit and auxiliary spheres are $O$ and $C$,
respectively. The angle at $C$ is $\varphi$. The figure is an axial
section; rotation about $OC$ gives the spherical cap.}
\label{fig:model-regions}
\end{figure}
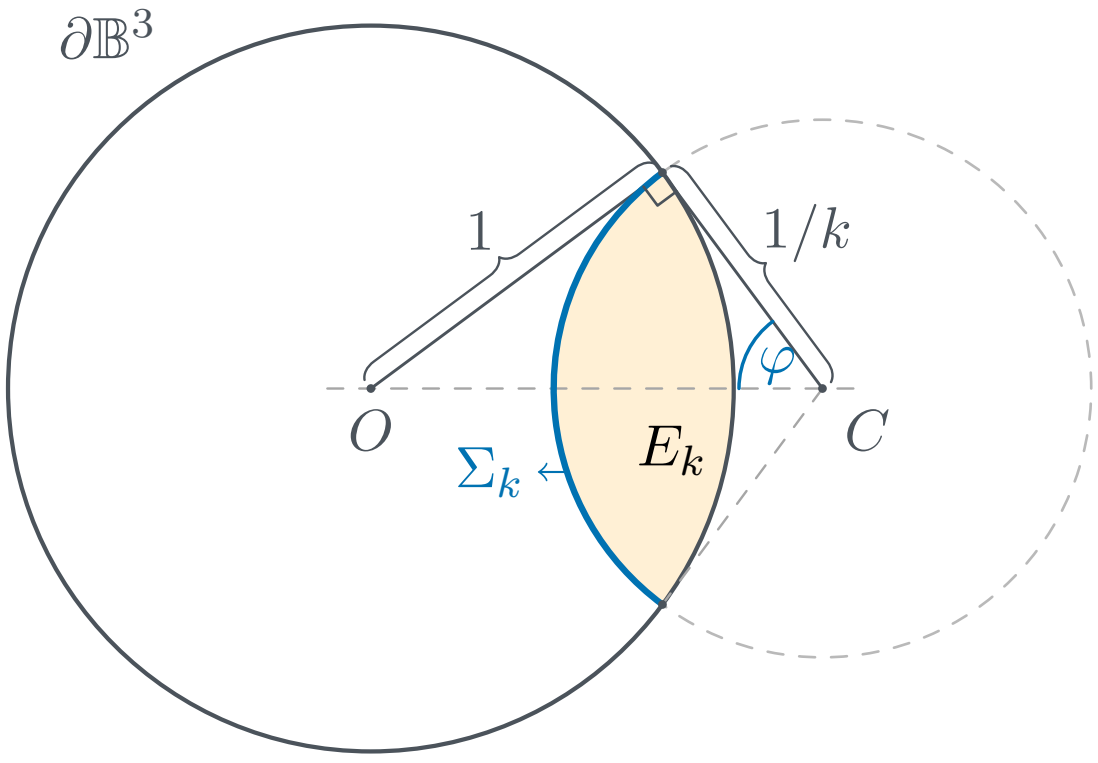

Let $\varphi\in(0,\pi/2)$ be half the central angle in the axial
section of Figure~\ref{fig:model-regions}, measured at the center $C$
of the auxiliary sphere. Orthogonality gives $k=\tan\varphi$.
We use
\[
 \lambda=\sqrt{1+k^2}=\frac1{\cos\varphi}\ge1
\]
as the parameter, with $\varphi=0$ in the half-ball limit, and set
\[
 V_0(\lambda)=|E_k|,\qquad A_0(\lambda)=|\Sigma_k|.
\]

\begin{prop}\label{prop:ball-model}
The relative isoperimetric regions in $\mathbb{B}^3$ are the regions $E_k$ and
their complements, up to rotations.
For $\lambda=\sqrt{1+k^2}\ge1$,
\begin{equation}\label{eq:ball-volume-area}
 \begin{aligned}
 V_0(\lambda)&=\frac\pi3\left[
 2-\frac{2\lambda^2+4\lambda+3}{\lambda(\lambda+1)}
 \sqrt{\frac{\lambda-1}{\lambda+1}}
 \right],\\
 A_0(\lambda)&=\frac{2\pi}{\lambda(\lambda+1)},\qquad
 |\partial\Sigma_k|=\frac{2\pi}{\lambda}.
 \end{aligned}
\end{equation}
Both functions are continuous on $[1,\infty)$ and strictly decreasing on
$(1,\infty)$, with
\[
 V_0(1)=\frac{2\pi}{3},\qquad A_0(1)=\pi.
\]
If $V_0(\lambda)=\tfrac{4\pi}{3}t$, where $0<t\le1/2$, then
\begin{equation}\label{eq:ball-profile-derivatives}
 \begin{aligned}
 h_{\mathbb{B}^3}(t)=\frac{3A_0(\lambda)}{4\pi},\qquad
 h_{\mathbb{B}^3}'(t)&=2\sqrt{\lambda^2-1},\qquad
 h_{\mathbb{B}^3}''(t)=-\frac{8\lambda^3(\lambda+1)^2}{3(2\lambda+1)},\\
 -h_{\mathbb{B}^3}(t)h_{\mathbb{B}^3}''(t)&=\frac{4\lambda^2(\lambda+1)}{2\lambda+1}.
 \end{aligned}
\end{equation}
In particular, $h_{\mathbb B^3}$ is strictly concave on $(0,1)$,
strictly increasing on $(0,1/2)$, strictly decreasing
on $(1/2,1)$, and $h_{\mathbb{B}^3}(t)/t$ is strictly decreasing on $(0,1/2]$. Moreover,
\[
 h_{\mathbb{B}^3}(1/2)=\frac34,\qquad
 h_{\mathbb{B}^3}''(1/2)=-\frac{32}{9},\qquad
 \frac{|\partial\Sigma_k|}{|\Sigma_k|}=\lambda+1,
\]
and $h_{\mathbb{B}^3}\in C^2(0,1)$.
\end{prop}

\begin{proof}
For $k>0$, referring to Figure~\ref{fig:model-regions}, we obtain the expression of $A_0(\lambda)$, $V_0(\lambda)$ and $|\partial\Sigma_k|$ in
\eqref{eq:ball-volume-area} by a standard computation. As $\lambda\downarrow1$, the region approaches
a half-ball so
\[
 V_0(1)=\frac{2\pi}{3},\qquad A_0(1)=\pi.
\]

For $\lambda>1$, a simple calculation gives
\[
 V_0'(\lambda)
 =-\frac{\pi(2\lambda+1)}
 {\lambda^2(\lambda+1)^2\sqrt{\lambda^2-1}}<0,
 \qquad
 A_0'(\lambda)=2\sqrt{\lambda^2-1}\,V_0'(\lambda)<0.
\]
Thus both functions are strictly decreasing. Since $V_0$ decreases from
$2\pi/3$ to $0$, each $t\in(0,1/2)$ determines a unique $\lambda>1$
through
\[
 V_0(\lambda)=\frac{4\pi}{3}t.
\]
Using $h_{\mathbb{B}^3}(t)=3A_0(\lambda)/(4\pi)$, the chain rule gives
\[
 h_{\mathbb{B}^3}'(t)=\frac{A_0'(\lambda)}{V_0'(\lambda)}
 =2\sqrt{\lambda^2-1},
\]
and
\[
 h_{\mathbb{B}^3}''(t)
 =\frac{4\pi}{3V_0'(\lambda)}\frac{2\lambda}{\sqrt{\lambda^2-1}}
 =-\frac{8\lambda^3(\lambda+1)^2}{3(2\lambda+1)}.
\]

Moreover, using the expressions for $t$ and
$h_{\mathbb{B}^3}'(t)$, we obtain
\[
 \begin{aligned}
 \frac{d}{dt}\left(\frac{h_{\mathbb{B}^3}(t)}{t}\right)=-\frac{\lambda+2-\sqrt{\lambda^2-1}}
 {2t^2(\lambda+1)(\lambda+\sqrt{\lambda^2-1})}<0.
 \end{aligned}
\]
Hence $h_{\mathbb{B}^3}(t)/t$ is strictly decreasing.
Using the expression in \eqref{eq:ball-volume-area}, we get
\[
 \frac{|\partial\Sigma_k|}{|\Sigma_k|}=\frac{|\partial\Sigma_k|}{A_0(\lambda)}=\lambda+1.
\]

Finally, let $t\xrightarrow{}\frac{1}{2}$, we have  $k\xrightarrow{}0$ and $\lambda\xrightarrow{}1$, and hence
\[
 h_{\mathbb{B}^3}(t)\longrightarrow\frac34,\qquad
 h_{\mathbb{B}^3}'(t)\longrightarrow0,\qquad
 h_{\mathbb{B}^3}''(t)\longrightarrow-\frac{32}{9}.
\]
Together with the symmetry $h_{\mathbb{B}^3}(t)=h_{\mathbb{B}^3}(1-t)$, these limits give values at $t=\frac{1}{2}$ and $h_{\mathbb{B}^3}\in C^2(0,1)$.
\end{proof}

We next compute the volume-normalized normal speed of the model regions
in $\mathbb{B}^3$. Although its expression contains  a $\cos\alpha$ term, it takes a simple affine form when parametrized by the area coordinate $Y$, which we defined below.

\begin{defn}[Area coordinate]\label{def:area-coordinate}
Let $\Sigma$ be a smooth Riemannian surface with boundary. Set
\[
 d(x)=\operatorname{dist}_\Sigma(x,\partial\Sigma),
 \qquad
 Y(x)=\bigl|\{z\in\Sigma:d(z)>d(x)\}\bigr|.
\]
Then $0\le Y\le|\Sigma|$, and $Y=|\Sigma|$ on $\partial\Sigma$.
\end{defn}
Parametrize the spherical cap by
\[
 \tilde{X}(k,\alpha,\omega)=
 \left(\frac{\lambda-\cos\alpha}{k},
       \frac{\sin\alpha}{k}\,\omega\right),
 \qquad \omega\in\mathbb{S}^1.
\]
Let $s=(\alpha,\omega)$, consider $$X(V_0, s)=\tilde{X}(k(V_0), s)$$ as a variation of the model spherical caps, with variation parameter $V_0$.
Define $$u_k(s)=\left<\frac{\partial X}{\partial V_0}(s), N(s)\right>,$$ where $N$ is outward unit normal to $\tilde{X}(k,\alpha,\omega)$.

\begin{prop}\label{lem:ball-model-speed}
For $k\ge0$, the volume-normalized normal speed on
$\Sigma_k\subset \mathbb{B}^3$ is
\begin{equation}\label{eq:ball-speed}
 u_k(x)=\frac1{A_0(\lambda)}\left[
 1+\frac{2Y(x)/A_0(\lambda)-1}{2\lambda+1}\right],
\end{equation}
it satisfies
\[
 \int_{\Sigma_k}u_k\,\dd\mu=1.
\]
\end{prop}

\begin{proof}

We have $N=(-\cos\alpha,\sin\alpha\,\omega)$.
Direct differentiation gives the normal speed:
\[
 \langle\partial_kX,N\rangle
 =-\frac{1-\cos\alpha/\lambda}{\lambda^2-1}.
\]
By the calculation in Proposition~\ref{prop:ball-model},
\[
 \frac{\dd}{\dd k}V_0(\lambda(k))
 =V_0'(\lambda)\frac{k}{\lambda}
 =-\frac{\pi(2\lambda+1)}{\lambda^3(\lambda+1)^2}.
\]
By the chain rule, we obtain
\[
 u_k(x)
 =\frac{\lambda^2(\lambda+1)}{\pi(2\lambda+1)(\lambda-1)}
 (\lambda-\cos\alpha).
\]
The first variation of volume then gives
\[
 \int_{\Sigma_k}u_k\,\dd\mu=1.
\]

In the spherical cap, $Y$ and $\alpha$ are clearly one-to-one correspondence, and a direct computation yields
\[
 Y(x)=\frac{2\pi}{\lambda^2-1}(1-\cos\alpha),
 \qquad
 \cos\alpha=1-\frac{(\lambda^2-1)Y(x)}{2\pi}.
\]
Substituting this into $u_k$ gives
\[
 u_k(x)=\frac1{A_0(\lambda)}\left[
 1+\frac{2Y(x)/A_0(\lambda)-1}{2\lambda+1}\right].
\]
At $k=0$, the isoperimetric surface becomes equatorial disk. It is easy to check that
$Y(x)=\pi\rho^2$ and $u_0(x)=2(1+\rho^2)/(3\pi)$, where $\rho$ is the radial coordinate. Moreover, they still satisfy the relation above.
\end{proof}

\section{Second variation estimates}\label{sec:second-variation}
In this section, we prove the following sharp upper estimate for the second variation on a free boundary isoperimetric interface.

\begin{prop}\label{prop:surface-estimate}
Let $\Sigma$ be a compact free boundary constant mean curvature surface in $M$ with $H=2k\ge 0$. Denote $\lambda=\sqrt{1+k^2}$. Then we have
\begin{equation*}
 \inf_{\substack{\int_\Sigma u\,\dd\mu=1}}
 |\Sigma|Q(u)
 \le -\frac{4\lambda^2(\lambda+1)}{2\lambda+1}.
\end{equation*}
Moreover, if $\frac{|\partial\Sigma|}{|\Sigma|}\neq\lambda+1$, the inequality is strict.
\end{prop}
As a consequence of Proposition \ref{prop:surface-estimate}, in view of \eqref{eq:ball-profile-derivatives}, we have
\begin{cor}
\label{prop:surface-estimate1}
Let $E$ be an isoperimetric region in $M$ with $\partial \Sigma\ne \emptyset$, $|E|=t|M|$ with $t\in (0,\frac12]$, and 
\[
 H_\Sigma=h_{\mathbb B^3}'(t),
\] 
then we have
\begin{equation*}
 \inf_{\substack{\int_\Sigma u\,\dd\mu=1}}
 |\Sigma|Q(u)
 \le h_{\mathbb{B}^3}(t)\,h_{\mathbb{B}^3}''(t).
\end{equation*}
\end{cor}

The main ingredient to prove Proposition \ref{prop:surface-estimate} is to find suitable test functions $u$ to estimate $Q_\Sigma(u)$. Note that
the model speed in Proposition~\ref{lem:ball-model-speed} is affine
in an area coordinate determined by distance to the boundary.
This motivates us to use this coordinate to construct normalized test function.

For a surface $\Sigma$ as in Definition~\ref{def:area-coordinate},
let $d$ and $Y$ be the distance and area coordinates defined there.
For almost every $\rho$ with nonempty level set, define
\[
 \ell\bigl(|\{d>\rho\}|\bigr)
 =\mathcal H^1(\{d=\rho\}).
\]

To estimate $Q$ for normal speeds that depends on the
area coordinate $Y$, we first establish the following two lemmas.

\begin{lem}
\label{lem:hartman-inner-parallel}
Let $\Sigma$ be as in Definition~\ref{def:area-coordinate}. Set
\[
 R=\max_\Sigma d,\qquad
 L(\rho)=\mathcal H^1(\{d=\rho\}),
 \qquad 0\le\rho<R.
\]
Then, for almost every $0<\rho<R$,
\begin{equation}\label{eq:hartman-inner-parallel}
 \begin{aligned}
 L(\rho)^2\le{}&|\partial\Sigma|^2-2\int_0^\rho L(s)
 \left(
 \int_{\partial\Sigma}k_g\,\dd\sigma
 +\int_{\{d<s\}}K_\Sigma\,\dd\mu
 \right)\dd s.
 \end{aligned}
\end{equation}
\end{lem}

\begin{proof}
Regard $\Sigma$ as a compact domain in a complete Riemannian surface,
with its metric unchanged. Hartman's inner-parallel estimates, as
recorded in \cite[\S~2.3, equations~(2.5)--(2.6)]{Ritore}, give
\[
 L'(s)\le
 -\int_{\partial\Sigma}k_g\,\dd\sigma
 -\int_{\{d<s\}}K_\Sigma\,\dd\mu
\]
for almost every $0<s<R$, together with
\[
 L(\rho)^2-L(0)^2
 \le\int_0^\rho 2L(s)L'(s)\,\dd s
\]
for almost every $0<\rho<R$. Since $L(s)\ge0$ and
$L(0)=|\partial\Sigma|$, combining these inequalities proves
\eqref{eq:hartman-inner-parallel}.
\end{proof}

\begin{lem}\label{lem:inner-parallel}
For the surface in Definition~\ref{def:area-coordinate}, every
$\psi\in L^1(0,|\Sigma|)$ satisfies
\begin{equation}\label{eq:uniform-area}
 \int_\Sigma\psi(Y)\,\dd\mu
 =\int_0^{|\Sigma|}\psi(y)\,\dd y.
\end{equation}
For almost every $0<y<|\Sigma|$,
\begin{equation}\label{eq:inner-parallel}
 \begin{aligned}
 \ell(y)^2\le{}&|\partial\Sigma|^2
 -2(|\Sigma|-y)\int_{\partial\Sigma}k_g\,\dd\sigma-2\int_\Sigma(Y-y)_+K_\Sigma\,\dd\mu,
 \end{aligned}
\end{equation}
where $(Y-y)_+=\max\{Y-y,0\}$. For $f\in H^1(0,|\Sigma|)$,
the composition $f(Y)$ belongs to $H^1(\Sigma)$ and
\begin{equation}\label{eq:gradient-area}
 \int_\Sigma|\nabla_\Sigma f(Y)|^2\,\dd\mu
 =\int_0^{|\Sigma|}\ell(y)^2 f'(y)^2\,\dd y.
\end{equation}
\end{lem}

\begin{proof}
Set
$
 a(\rho)=|\{d>\rho\}|
$
and write
$
 L(\rho)=\ell(a(\rho)).
$
The coarea formula gives $a'(\rho)=-L(\rho)$ for almost every
$0<\rho<R$. Since $Y=a(d)$, we obtain
\[
 \begin{aligned}
 \int_\Sigma\psi(Y)\,\dd\mu
 &=\int_0^R\psi(a(\rho))L(\rho)\,\dd\rho=\int_0^{|\Sigma|}\psi(y)\,\dd y,
 \end{aligned}
\]
which proves \eqref{eq:uniform-area}.

By Lemma~\ref{lem:hartman-inner-parallel},
\[
 \begin{aligned}
 L(\rho)^2\le{}&|\partial\Sigma|^2-2\int_0^\rho L(s)
 \left(
 \int_{\partial\Sigma}k_g\,\dd\sigma
 +\int_{\{d<s\}}K_\Sigma\,\dd\mu
 \right)\dd s.
 \end{aligned}
\]
Using $a'=-L$ and Fubini's theorem, we have
\[
 \int_0^\rho L(s)\,\dd s=|\Sigma|-a(\rho)
\]
and
\[
 \begin{aligned}
 &\int_0^\rho L(s)
 \left(\int_{\{d<s\}}K_\Sigma\,\dd\mu\right)\dd s=\int_{\{d<\rho\}}
 \left(\int_{d(x)}^\rho L(s)\,\dd s\right)
 K_\Sigma(x)\,\dd\mu=\int_\Sigma
 \bigl(Y-a(\rho)\bigr)_+K_\Sigma\,\dd\mu.
 \end{aligned}
\]
Setting $y=a(\rho)$ proves \eqref{eq:inner-parallel}.

Finally, \eqref{eq:inner-parallel} shows that $\ell$ is essentially
bounded. Thus $a$ and $Y=a(d)$ are Lipschitz, and
\[
 |\nabla_\Sigma Y|=\ell(Y)
 \quad\text{almost everywhere}.
\]
For smooth $f$, the chain rule and \eqref{eq:uniform-area} give
\[
 \begin{aligned}
 \int_\Sigma|\nabla_\Sigma f(Y)|^2\,\dd\mu
 &=\int_\Sigma f'(Y)^2\ell(Y)^2\,\dd\mu=\int_0^{|\Sigma|}\ell(y)^2f'(y)^2\,\dd y.
 \end{aligned}
\]
Since $\ell$ is essentially bounded, approximation by smooth functions
extends this identity to every $f\in H^1(0,|\Sigma|)$ and gives
$f(Y)\in H^1(\Sigma)$.
\end{proof}
We next estimate $Q$ for test functions depending on $Y$ and satisfying
the conditions in \eqref{eq:admissible-F}.

\begin{lem}\label{lem:transplant}
Let $M$ satisfy the assumptions of
Section~\ref{sec:preliminaries}, and let $\Sigma\subset M$
satisfy the assumptions of Definition~\ref{def:area-coordinate}.
Suppose that $\Sigma$ has free boundary and constant mean
curvature $H=2k\ge0$. Let $F\in H^1(0,1)$ satisfy
\begin{equation}\label{eq:admissible-F}
 F\ge0,\qquad \int_0^1F(z)\,\dd z=1,
 \qquad
 F(z)^2\ge\int_0^z(z-w)F'(w)^2\,\dd w
 \quad(0\le z\le1).
\end{equation}
Set
\[
 \theta=\frac{|\partial\Sigma|}{|\Sigma|},
 \qquad
 u(x)=\frac1{|\Sigma|}F\!\left(\frac{Y(x)}{|\Sigma|}\right).
\]
Then $u\in H^1(\Sigma)$ with  $\int_\Sigma u\,\dd\mu=1$ and
\begin{equation}\label{eq:transplanted-bound}
 |\Sigma|Q(u)\le\widetilde Q(k,\theta;F).
\end{equation}
Here
\begin{equation}\label{eq:tildeQ}
 \begin{aligned}
 \widetilde Q(k,\theta;F)
 :={}&-2k^2\int_0^1F(z)^2\,\dd z-\theta F(1)^2\\
 &+\int_0^1
 \bigl[\theta^2-2\theta(1-z)-k^2(1-z)^2\bigr]F'(z)^2\,\dd z.
 \end{aligned}
\end{equation}
In particular, the affine functions
\[
 F_\beta(z)=1+\beta(2z-1),\qquad 0\le\beta\le1,
\]
satisfy \eqref{eq:admissible-F}, in which case
\begin{equation}\label{eq:affine-tildeQ}
 |\Sigma|Q(u)\le\widetilde Q(k,\theta;F_\beta)
 =-2k^2-\theta-2\theta\beta
 +(4\theta^2-5\theta-2k^2)\beta^2.
\end{equation}
%There are $u_j\in C^\infty(\Sigma)$ with $\int_\Sigma u_j\,\dd\mu=1$
%such that $u_j\to u$ in $H^1(\Sigma)$ and $Q(u_j)\to Q(u)$.
\end{lem}

\begin{proof}
Put
\[
 f(y)=\frac1{|\Sigma|}F\!\left(\frac y{|\Sigma|}\right),
 \qquad u=f(Y).
\]
Lemma~\ref{lem:inner-parallel} gives $u\in H^1(\Sigma)$ and
\[
 \int_\Sigma u\,\dd\mu
 =\int_0^{|\Sigma|}f(y)\,\dd y=1.
\]
Since $Y=|\Sigma|$ on $\partial\Sigma$, we also have
$u=f(|\Sigma|)$ there.

We first estimate the gradient term. By
Lemma~\ref{lem:inner-parallel} and Fubini's theorem,
\begin{equation}\label{eq:transplant-gradient}
 \begin{aligned}
 &\int_\Sigma|\nabla_\Sigma u|^2\,\dd\mu
 =\int_0^{|\Sigma|}\ell(y)^2f'(y)^2\,\dd y\\
 \le{}&|\partial\Sigma|^2\int_0^{|\Sigma|}f'(y)^2\,\dd y\\&-2|\partial\Sigma|\int_0^{|\Sigma|}
 (|\Sigma|-y)f'(y)^2\,\dd y-2\int_\Sigma K_\Sigma
 \left(\int_0^Y(Y-y)f'(y)^2\,\dd y\right)\dd\mu,
 \end{aligned}
\end{equation}
where we used $k_g=\II(T,T)\ge1$ along $\partial\Sigma$,
with $T$ a unit tangent to $\partial\Sigma$.

To handle the curvature terms, note that $H=2k$ and
$\Ric_M\ge0$ imply
\[
 |A_\Sigma|^2+\Ric_M(N,N)\ge2k^2.
\]
The Gauss equation also gives
\begin{equation}\label{eq:gauss-jacobi-bound}
 \begin{aligned}
 |A_\Sigma|^2+\Ric_M(N,N)+2K_\Sigma
 &=4k^2+\Ric_M(e_1,e_1)+\Ric_M(e_2,e_2)\ge4k^2,
 \end{aligned}
\end{equation}
where $e_1,e_2$ form an orthonormal tangent frame.
Condition~\eqref{eq:admissible-F}, after rescaling, reads
\[
 f(Y)^2\ge\int_0^Y(Y-y)f'(y)^2\,\dd y.
\]
Using the preceding two curvature bounds, we obtain
\begin{align}
 &\bigl(|A_\Sigma|^2+\Ric_M(N,N)\bigr)f(Y)^2
 +2K_\Sigma\int_0^Y(Y-y)f'(y)^2\,\dd y\notag\\
 &\quad=\bigl(|A_\Sigma|^2+\Ric_M(N,N)\bigr)
 \left[f(Y)^2-\int_0^Y(Y-y)f'(y)^2\,\dd y\right]\notag\\
 &\qquad+\bigl(|A_\Sigma|^2+\Ric_M(N,N)+2K_\Sigma\bigr)
 \int_0^Y(Y-y)f'(y)^2\,\dd y\notag\\
 &\quad\ge2k^2f(Y)^2
 +2k^2\int_0^Y(Y-y)f'(y)^2\,\dd y.
 \label{eq:transplant-curvature}
\end{align}
Moreover, Lemma~\ref{lem:inner-parallel} and Fubini's theorem give
\begin{equation}\label{eq:transplant-moment}
 \int_\Sigma\left(\int_0^Y(Y-y)f'(y)^2\,\dd y\right)\dd\mu
 =\frac12\int_0^{|\Sigma|}(|\Sigma|-y)^2f'(y)^2\,\dd y.
\end{equation}
Substituting \eqref{eq:transplant-gradient}--\eqref{eq:transplant-moment}
into the expression for $Q(u)$ in \eqref{eq:Q}, and using
\eqref{eq:uniform-area} together with $\II(N,N)\ge1$, we obtain
\[
 \begin{aligned}
 Q(u)\le{}&\int_0^{|\Sigma|}
 \Bigl[|\partial\Sigma|^2-2|\partial\Sigma|(|\Sigma|-y)
 -k^2(|\Sigma|-y)^2\Bigr]f'(y)^2\,\dd y\\
 &-2k^2\int_0^{|\Sigma|}f(y)^2\,\dd y
 -|\partial\Sigma|f(|\Sigma|)^2.
 \end{aligned}
\]
Changing variables $y=|\Sigma|z$ and multiplying by $|\Sigma|$,
we obtain
\[
 |\Sigma|Q(u)\le\widetilde Q(k,\theta;F).
\]

For $F_\beta(z)=1+\beta(2z-1)$, with $0\le\beta\le1$,
nonnegativity and normalization are immediate, and
\[
 F_\beta(z)^2-\int_0^z(z-w)F_\beta'(w)^2\,\dd w
 =(1-\beta)^2+4\beta(1-\beta)z+2\beta^2z^2\ge0.
\]
Direct integration gives \eqref{eq:affine-tildeQ}. %Finally, smooth
%approximation in $H^1(\Sigma)$, followed by normalization of the
%integrals, gives the sequence $u_j$; continuity of the trace map
%ensures $Q(u_j)\to Q(u)$.
\end{proof}

Lemma~\ref{lem:transplant} uses the integral inequality in
\eqref{eq:admissible-F} to control the curvature terms and simplify
the second variation estimate. It is therefore natural to seek a
more transparent sufficient condition for this inequality.
The following lemma shows that, for nonnegative, nondecreasing
functions $F$, such a condition is provided by the convexity
of $F^{3/2}$.

\begin{lem}\label{lem:convex-admissibility}
Let $F\in H^1(0,1)\cap C^2(0,1)$ be nonnegative and nondecreasing.
If $F^{3/2}$ is convex, then
\[
 F(z)^2\ge\int_0^z(z-w)F'(w)^2\,\dd w,
 \qquad 0\le z\le1.
\]
\end{lem}

\begin{proof}
The convexity of $F^{3/2}$ gives
\[
 \begin{aligned}
 (F^2)''-F'^2
 %&=F'^2+2FF''\\
 =\frac43F^{1/2}\bigl(F^{3/2}\bigr)''\ge0.
 \end{aligned}
\]
The identity is computed where $F>0$; at zeros of $F$, we have
$F'=0$, so the inequality also holds.

For $0<\delta<z<1$, integration by parts therefore yields
\[
 \begin{aligned}
 &\int_\delta^z(z-w)F'(w)^2\,\dd w
 \le\int_\delta^z(z-w)(F(w)^2)''\,\dd w\\
 &=F(z)^2-F(\delta)^2
   -2(z-\delta)F(\delta)F'(\delta)\le F(z)^2,
 \end{aligned}
\]
where the last inequality follows from $F\ge0$ and $F'\ge0$.
Letting $\delta\downarrow0$, monotone convergence gives
\[
 \int_0^z(z-w)F'(w)^2\,\dd w\le F(z)^2.
\]
The endpoint cases follow by continuity, since $F\in H^1(0,1)$.
\end{proof}

%If we apply this criterion to the power functions
%$F(z)=(p+1)z^p.$
%The factor $p+1$ ensures that $\int_0^1F(z)\,\dd z=1$.
%For $p\ge2/3$, we have $F\in H^1(0,1)$ and $F^{3/2}$ is convex.
%Thus Lemma~\ref{lem:convex-admissibility} shows that $F$ satisfies
%all the admissibility conditions in \eqref{eq:admissible-F}.

Now we are ready to prove Proof of Proposition \ref{prop:surface-estimate}.

\medskip

\noindent{\it Proof of Proposition \ref{prop:surface-estimate}.}
We shall use different $F$ according  different relations between $\theta$ and $k$, We divide into three cases.

\textit{Case 1: $\theta\ge\lambda+1$.}
For fixed $k$ and $\theta$, the expression in
\eqref{eq:affine-tildeQ} is a quadratic polynomial in $\beta$.
Since $k^2=\lambda^2-1$ and $\theta\ge\lambda+1$,
\[
 k^2\le\theta^2-2\theta,
 \qquad
 4\theta^2-5\theta-2k^2\ge\theta(2\theta-1)>0.
\]
Thus its minimum is attained where
\[
 -2\theta+2(4\theta^2-5\theta-2k^2)\beta=0.
\]
We therefore choose
\[
 \beta=\frac{\theta}{4\theta^2-5\theta-2k^2},
 \qquad F(z)=1+\beta(2z-1).
\]
The preceding bound gives
\[
 0<\beta\le\frac1{2\theta-1}\le1,
\]
so Lemma~\ref{lem:transplant} applies. When $\theta=\lambda+1$,
this choice reduces to
\[
 \beta=\frac1{2\lambda+1},
\]
which agrees with the affine parameter of the model speed in
Proposition~\ref{lem:ball-model-speed}.

Substituting this choice into \eqref{eq:affine-tildeQ}, we obtain
\[
 |\Sigma|Q(u)\le-\left(
 2k^2+\theta+\frac{\theta^2}{4\theta^2-5\theta-2k^2}
 \right).
\]
For fixed $k$, the expression in parentheses is strictly increasing
on $[\lambda+1,\infty)$. Indeed,
\[
 \begin{aligned}
 \qquad&\frac{\dd}{\dd\theta}\left(
 2k^2+\theta+\frac{\theta^2}{4\theta^2-5\theta-2k^2}
 \right)
 =1-\frac{5\theta^2+4\theta k^2}
 {(4\theta^2-5\theta-2k^2)^2}\\
 &\ge1-\frac{4\theta-3}{(2\theta-1)^2}=\frac{4(\theta-1)^2}{(2\theta-1)^2}>0.
 \end{aligned}
\]
Consequently,
\[
 \begin{aligned}
 |\Sigma|Q(u)
 &\le-\left(2k^2+\lambda+1+\frac{\lambda+1}{2\lambda+1}\right)=-\frac{4\lambda^2(\lambda+1)}{2\lambda+1},
 \end{aligned}
\]
and equality in the above inequality holds only if \(\theta = \lambda + 1\).

\medskip
\textit{Case 2: $\frac32<\theta<\lambda+1$.}
We first take
\[
 F(z)=1+\beta(2z-1),
 \qquad \beta=\frac1{2\lambda+1}.
\]
So \eqref{eq:affine-tildeQ} gives
\[
 \widetilde Q(k,\theta;F)
 =-\frac{4\lambda^2(\lambda+1)}{2\lambda+1}
 +\frac{4(\lambda+1-\theta)(\lambda^2+\lambda+1-\theta)}
 {(2\lambda+1)^2}.
\]
The last term is positive, so this choice is insufficient to get the desired estimate.

However, the coefficient of $F'^2$ in \eqref{eq:tildeQ} is negative
at $z=0$, since
\[
 \theta^2-2\theta-k^2
 =(\theta-\lambda-1)(\theta+\lambda-1)<0.
\]
This suggests adding
a small perturbation.

Choose
\[
 0<b<1+2\beta-\beta^2,
\]
and, for $0<\varepsilon<1$, set
\[
 h_\varepsilon(z)
 =\sqrt{b\varepsilon}\min\left\{\frac z\varepsilon,1\right\},
 \qquad
 F_\varepsilon(z)
 =\frac{F(z)+h_\varepsilon(z)}
 {1+\int_0^1h_\varepsilon(w)\,\dd w}.
\]
Then $F_\varepsilon\ge0$, $\int_0^1F_\varepsilon\,\dd z=1$, and
$F_\varepsilon\to F$ uniformly as $\varepsilon\xrightarrow[]{}0$.
Meanwhile,
\[
 h_\varepsilon'(z)
 =\sqrt{\frac b\varepsilon}\,\mathbf1_{(0,\varepsilon)}(z),
 \qquad
 \int_0^1h_\varepsilon'(z)^2\,\dd z=b.
\]

We next check that $F_\varepsilon$ satisfies
\eqref{eq:admissible-F}. A direct calculation gives, uniformly for
$z\in[0,1]$,
\[
 F_\varepsilon(z)^2
 -\int_0^z(z-w)F_\varepsilon'(w)^2\,\dd w
 \longrightarrow F(z)^2-2\beta^2z^2-bz.
\]
Since $0<\beta\le1/3$, the function
\[
 \frac{F(z)^2-2\beta^2z^2}{z}
 =\frac{(1-\beta)^2}{z}
 +4\beta(1-\beta)+2\beta^2z
\]
is decreasing in $z$ on $(0,1]$. Consequently,
\[
 F(z)^2-2\beta^2z^2-bz
 \ge(1+2\beta-\beta^2-b)z>0
 \qquad(z>0).
\]
At $z=0$, its value is $(1-\beta)^2>0$. The limiting function
therefore has a positive minimum on $[0,1]$, and hence $F_\varepsilon$ satisfies \eqref{eq:admissible-F} for
sufficiently small $\varepsilon$.

Using the expression for $h_\varepsilon'$ in \eqref{eq:tildeQ},
we obtain
\[
 \lim_{\varepsilon\downarrow0}
 \widetilde Q(k,\theta;F_\varepsilon)
 =\widetilde Q(k,\theta;F)
 +b(\theta^2-2\theta-k^2).
\]
Letting $\varepsilon\xrightarrow{}0$ and
$b\xrightarrow{}1+2\beta-\beta^2$, gives
\[
 \begin{aligned}
 \inf_{\substack{
                  \int_\Sigma u\,\dd\mu=1}}
 |\Sigma|Q(u)
 \le{}&\widetilde Q(k,\theta;F)+(1+2\beta-\beta^2)(\theta^2-2\theta-k^2).
 \end{aligned}
\]

Finally, keeping $k$ and $\beta$ fixed, a direct calculation gives
\[
 \begin{aligned}
 &\frac{\dd}{\dd\theta}\Big[
 \widetilde Q(k,\theta;F)
 +(1+2\beta-\beta^2)(\theta^2-2\theta-k^2)
 \Big]
 =(2\theta-3)(1+2\beta)+(6\theta-3)\beta^2>0
 \end{aligned}
\]
for $\theta>3/2$. At $\theta=\lambda+1$,
\[
 \widetilde Q(k,\lambda+1;F)
 =-\frac{4\lambda^2(\lambda+1)}{2\lambda+1}.
\]
By strict monotonicity,
\[
 \inf_{\substack{
                  \int_\Sigma u\,\dd\mu=1}}
 |\Sigma|Q(u)
 <-\frac{4\lambda^2(\lambda+1)}{2\lambda+1},
\]
as required.

\medskip
\textit{Case 3: $0<\theta\le3/2$.}
For $p\ge2/3$, consider the admissible power function
\[
 F(z)=(p+1)z^p.
\]
Lemma~\ref{lem:convex-admissibility} shows that $F$ satisfies
all the admissibility conditions in \eqref{eq:admissible-F}.
Substituting this function into Lemma~\ref{lem:transplant} and
integrating gives
\[
 \begin{aligned}
 |\Sigma|Q(u)\le{}&
 -\frac{(p+1)^2\theta(3p-1-p^2\theta)}{2p-1}-k^2\frac{(p+1)^2(5p-2)}{(2p-1)(2p+1)}.
 \end{aligned}
\]
We seek the stronger upper bound $-4(1+k^2)$. The coefficient of
$k^2$ already satisfies
\[
 \begin{aligned}
 \frac{(p+1)^2(5p-2)}{(2p-1)(2p+1)}
 &=4+\frac{(p-1)^2(5p+2)}{(2p-1)(2p+1)}\ge4.
 \end{aligned}
\]
It therefore remains to choose $p$ so that
\[
 \frac{(p+1)^2\theta(3p-1-p^2\theta)}{2p-1}\ge4.
\]
To simplify this expression, write
\[
 3p-1-p^2\theta=(2p-1)+p(1-p\theta).
\]
We choose
$
 p=\frac1\theta,
$
which is admissible since $\theta\le3/2$. The remaining coefficient
then becomes
\[
 \begin{aligned}
 \frac{(p+1)^2\theta(3p-1-p^2\theta)}{2p-1}
 &=(p+1)^2\theta=\frac{(p+1)^2}{p}
 %&=4+\frac{(p-1)^2}{p}\\
 \ge4.
 \end{aligned}
\]
Consequently, Lemma~\ref{lem:transplant} and its smooth approximation
yield
\[
 \begin{aligned}
 \inf_{\substack{
                  \int_\Sigma u\,\dd\mu=1}}
 |\Sigma|Q(u)
 &\le-4(1+k^2)=-4\lambda^2<-\frac{4\lambda^2(\lambda+1)}{2\lambda+1}.
 \end{aligned}
\]
This completes the proof.

\qed

\section{Exclusion of closed interfaces at global profile contacts}
\label{sec:closed-interface-exclusion}
 Isoperimetric regions in $\mathbb{B}^3$ are spherical caps, which intersects with $\partial\mathbb{B}^3$ . However,
an isoperimetric region in a compact manifold $M$ with $\Ric\ge0$ and $ \II_{\partial M}\ge g|_{T\partial M}$ could lie inside ${\rm int}M$, see the example in Proposition \ref{prop:closed-interface-example} in Appendix.  Fortunately, in this section, we shall prove  that, for the volume ratio which attains a non-positive minimum point of difference of isoperimetric profiles,  an isoperimetric region must meets $\partial M$. 
\begin{prop}\label{prop:closed-contact-exclusion}
Suppose that $t_0\in(0,1)$ satisfies
\begin{equation}\label{eq:closed-global-contact}
 \begin{gathered}
 h_M(t)-h_{\mathbb B^3}(t)
 \ge h_M(t_0)-h_{\mathbb B^3}(t_0)
 \qquad (0\le t\le1),\\
 h_M(t_0)\le h_{\mathbb B^3}(t_0).
 \end{gathered}
\end{equation}
Then the relative interface of every isoperimetric region of volume
$t_0|M|$ meets $\partial M$.
\end{prop}

In this section, we always assume \eqref{eq:closed-global-contact}. Furthermore, by the symmetry of the two profiles, we may assume that
$0<t_0\le1/2$. Let $E$ be an isoperimetric region of volume
$t_0|M|$ and $\Sigma=\partial E\cap {\rm int}M$ be its relative interface.
We assume by contradiction that $\Sigma$ is closed and contained in $\operatorname{int}M$.

\begin{prop}\label{lem:closed-contact-data}
We have $E\Subset\operatorname{int}M$,  and $\Sigma$ is connected. The mean curvature of $\Sigma$ with respect to $E$ satisfies
\[
 H=2k=h_{\mathbb B^3}'(t_0)\ge2.
\]
\end{prop}
\begin{proof}
Proposition~\ref{lem:upper-support} gives
$H=h_{\mathbb B^3}'(t_0)\ge0$. Since $\partial M$ is connected and $\Sigma\Subset\operatorname{int}M$, a collar of $\partial M$
lies entirely in either $E$ or $M\setminus E$. Choose one of $E$ and $M\setminus E$ that lies in \(\operatorname{int} M\), and denote it by \(F\).
Let $\gamma:[0,L]\to M$ be a shortest unit geodesic
from $\Sigma$ to $\partial M$. It meets both surfaces orthogonally. The second variation formula for length gives
\[
 H_{\partial F}(\gamma(0))-H_{\partial M}(\gamma(L))
 -\int_0^L\Ric_M(\dot\gamma,\dot\gamma)\,\dd r\ge0,
\]
where both mean curvatures are taken with respect to the outward normals.
Thus $H_{\partial F}(\gamma(0))\ge H_{\partial M}(\gamma(L))\ge2$. Since $H\ge0$, whereas $H_{\partial F}\ge2$, we must have
$F=E$; otherwise, $H_{\partial F}=-H\le0$.
Consequently, $E\Subset\operatorname{int}M$ and $H\ge2$.

The connectedness of $\Sigma$ follows from \cite[Proposition~3.9(ii)]{BayleRosales}. It shows that if $\Sigma$ were disconnected, then $H=0$, contradicting $H\ge2$.
\end{proof}

\begin{prop}\label{lem:closed-contact-bounds}
The Willmore energy of $\Sigma$ satisfies
\begin{equation}\label{eq:closed-willmore-upper-bound}
 \frac14\int_\Sigma H^2<\frac{|\partial M|}{2}.
\end{equation}
\end{prop}

\begin{proof}Set $\alpha_*=\frac{h_M(t_0)}{h_{\mathbb B^3}(t_0)}\in(0,1]$. 
By \eqref{eq:closed-global-contact},
\begin{equation}\label{eq:closed-profile-lower-bound}
 \begin{aligned}
 h_M(t)
 &\ge h_{\mathbb B^3}(t)
 +h_M(t_0)-h_{\mathbb B^3}(t_0)\\
 &=h_{\mathbb B^3}(t)
 -(1-\alpha_*)h_{\mathbb B^3}(t_0).
 \end{aligned}
\end{equation}
The model area formula gives
\begin{equation}\label{eq:closed-willmore-volume-bound}
 \begin{aligned}
 \frac14\int_\Sigma H^2
 &=k^2|\Sigma|=\alpha_*|M|\,k^2h_{\mathbb B^3}(t_0)=\frac32\alpha_*|M|\frac{k^2}{\lambda(\lambda+1)}\\
 &=\frac32\alpha_*|M|\left(1-\frac1\lambda\right)
 <\frac32\alpha_*|M|.
 \end{aligned}
\end{equation}
Since $\alpha_*\le1$ and $3|M|\le|\partial M|$ by
Lemma~\ref{lem:geometry-three},
\eqref{eq:closed-willmore-upper-bound} follows.
\end{proof}

\subsection{A lower bound for Willmore energy}
The aim of this subsection is devoted to prove the following
\begin{equation}\label{eq:closed-willmore-lower-bound}
\frac14\int_\Sigma H^2\ge\frac{|\partial M|}{2}.
\end{equation}
From the contradiction given by \eqref{eq:closed-willmore-upper-bound} and \eqref{eq:closed-willmore-lower-bound}, we get the conclusion of Proposition \ref{prop:closed-contact-exclusion}.

To prove \eqref{eq:closed-willmore-lower-bound}, we need to relate the Willmore energy of $\Sigma$ to the
area of $\partial M$, we use the map along the outward
normal geodesics from $\Sigma$.

\begin{figure}[htbp]
 \centering
 \includegraphics[width=0.5\textwidth]{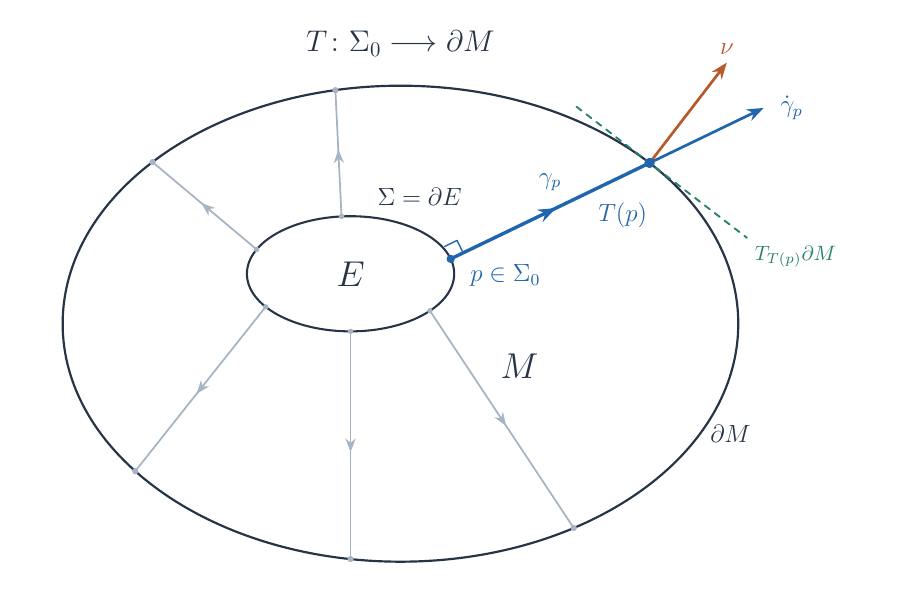}
 \caption{A schematic illustration of the map $T$.
 The outward normal geodesic $\gamma_p$ starts at
 $p\in\Sigma_0$ and first meets $\partial M$ at $T(p)$.}
 \label{fig:first-hit-map}
\end{figure}

Let $E\Subset\operatorname{int}M$ be a domain with smooth boundary
$\Sigma=\partial E$. Let ${\rm d}$ denote distance function of $M$ and $d_E={\rm d}(E,\cdot).$
For $p\in\Sigma$, let $\gamma_p$ be the unit-speed geodesic
starting at $p$ in the outward normal direction. Let
$\Sigma_0\subset\Sigma$ consist of those $p$ for which $\gamma_p$
reaches $\partial M$ and its segment up to the first intersection 
realizes the distance from $E$ to that point. We define
\[
 T\colon\Sigma_0\longrightarrow\partial M
\]
by letting $T(p)$ be the first intersection of $\gamma_p$ with
$\partial M$. In other words,
$$T(p)=\exp_p(\tau(p)N(p))$$
for $\tau(p)=d_E(T(p))$. See Figure~\ref{fig:first-hit-map}.
The next lemma gives the properties of $T$.

\begin{lem}\label{lem:boundary-distance}\

\begin{enumerate}
    \item[(1)] $\Sigma_0$ is compact and $T$ maps $\Sigma_0$ onto
$\partial M$.

\item[(2)] There exists a constant $\epsilon>0$ such that
\[
 \bigl\langle \dot\gamma_p\bigl(d_E(T(p))\bigr),
 \nu(T(p))\bigr\rangle \ge \epsilon
 \qquad\text{for every }p\in\Sigma_0.
\]

\item[(3)]The map $T$ extends smoothly near each point of $\Sigma_0$,
and its area Jacobian satisfies
\begin{equation}\label{eq:first-hit-jacobian}
\operatorname{Jac}T(p)=\frac{J_p(\tau(p)))}{
 \bigl\langle \dot\gamma_p\bigl(d_E(T(p))\bigr),
 \nu(T(p))\bigr\rangle}
,
\end{equation}
where $J_p(\tau(p))$ is the area Jacobian for normal exponential map of $\Sigma$ from $p$ evaluated at $\tau(p)$.

\item[(4)] $d_E|_{\partial M}$ is locally semiconcave.

\item[(5)]
For
almost every $y\in\partial M$, there is a unique minimizing
geodesic from $E$ to $y$, and its endpoint is nonfocal with
respect to $\Sigma$. At $y$, %, writing $T^{-1}(y)=\{p\}$,
we have
\begin{equation}\label{eq:boundary-distance-angle}
 \bigl\langle \dot\gamma_p\bigl(d_E(y)\bigr),\nu(y)\bigr\rangle
 =\sqrt{1-\bigl|\nabla_{\partial M}d_E(y)\bigr|^2}
 \ge \epsilon.
 \end{equation}
\end{enumerate}
\end{lem}

\begin{proof}
For each $y\in\partial M$, a minimizing geodesic from $E$ to $y$
starts on $\Sigma$ in the outward normal direction. By strict convexity of $\partial M$, a geodesic contained in
$M$ cannot touch $\partial M$ tangentially
\cite[Lemma~3.1.12]{PaternainSaloUhlmann}.
Thus the geodesic first meets $\partial M$ at $y$ and meets it
transversely from the interior. This proves that $T$ is onto
and that \[
 \bigl\langle\dot\gamma_p(d_E(T(p))),\nu(T(p))\bigr\rangle>0
 \qquad\text{for every }p\in\Sigma_0.
\]

The graph of $T$ is closed in $\Sigma\times\partial M$.
Indeed, suppose $(p_j,T(p_j))\to(p,y)$. Then
$d_E(T(p_j))\to d_E(y)$, so smooth dependence on initial
data shows that $\gamma_p|_{[0,d_E(y)]}$ lies in $M$ and
ends at $y$. This segment realizes the distance from $E$
to $y$. By strict convexity, $y$ is its first intersection
with $\partial M$. Thus $p\in\Sigma_0$ and $T(p)=y$.
The graph is therefore compact, as is its projection
$\Sigma_0$. 
Hence $\bigl\langle \dot\gamma_p\bigl(d_E(T(p))\bigr),
 \nu(T(p))\bigr\rangle$ has a positive minimum.

Fix $p\in\Sigma_0$ and write $y=T(p)$. In a smooth extension
of $M$, the geodesics $\gamma_q$ depend smoothly on $q$.
Since $\gamma_p$ meets $\partial M$ transversely at $y$,
the implicit function theorem gives an intersection near $y$
that depends smoothly on $q$. For $q$ close to $p$, the earlier
compact segment stays in the interior of $M$, so this is still
the first intersection. This gives a smooth local extension of $T$.

Let $e_i, i=1,2$ be an orthonormal basis of $T_p\Sigma$ and $\mathcal{J}_{e_i}$ be the Jacobi field along $\gamma_p$ obtained
by varying the initial point in the direction $e_i$. Then
\[
 \begin{cases}
 \nabla_{\dot\gamma_p}^2 \mathcal{J}_{e_i}+R(\mathcal{J}_{e_i},\dot\gamma_p)\dot\gamma_p=0,\\
 \mathcal{J}_{e_i}(0)=e_i,\qquad \nabla_{\dot\gamma_p}\mathcal{J}_{e_i}(0)=\nabla_{e_i}N.
 \end{cases}
\]
By the Gauss lemma, $\mathcal{J}_{e_i}(\tau(p))$ is orthogonal to
$\dot\gamma_p(\tau(p))$. The chain rule shows that
$dT_p(e_i)-\mathcal{J}_{e_i}(\tau(p))$ is parallel to
$\dot\gamma_p(\tau(p))$. In the following calculation, $\mathcal{J}_{e_i}$ and $\dot\gamma_p$
are evaluated at $\tau(p)$. Since $dT_p(e_1)$ and $dT_p(e_2)$
are tangent to $\partial M$, we have
\[
 \operatorname{Jac}T(p)
 =\bigl|\det(dT_p(e_1),dT_p(e_2),\nu(T(p)))\bigr|.
\]
It follows that %the Jacobi vectors are perpendicular to
%the unit vector $\dot\gamma_p$. Therefore
\[
 \begin{aligned}
 J_p(\tau (p))
 &=\bigl|\det(\mathcal{J}_{e_1},\mathcal{J}_{e_2},\dot\gamma_p)\bigr|=\bigl|\det(dT_p(e_1),dT_p(e_2),\dot\gamma_p)\bigr|\\
 &=\langle\dot\gamma_p,\nu(T(p))\rangle\,
   \bigl|\det(dT_p(e_1),dT_p(e_2),\nu(T(p)))\bigr|=\langle\dot\gamma_p,\nu(y)\rangle\,\operatorname{Jac}T(p).
 \end{aligned}
\]
The second equality follows because $dT_p(e_i)-\mathcal{J}_{e_i}$ is
parallel to $\dot\gamma_p$. 
This proves \eqref{eq:first-hit-jacobian}.

Fix $\varepsilon\in(0,{\rm d}(E,\partial M))$ sufficiently small
and take a smaller convex boundary coordinate neighborhood
$V$ with diameter less than $\varepsilon/2$, so that
the terminal segments of length $\varepsilon$ of minimizing
geodesics to points of $V$ lie in a fixed compact subset of
the strongly convex neighborhood. For $y\in V$, take $q$ on a minimizing geodesic from $E$ to
$y$ and satisfy ${\rm d}(q,y)=\varepsilon$. Then $d_E(q)=d_E(y)-\varepsilon$.
The triangle inequality gives
\[
 d_E(x)-d_E(y)\le {\rm d}(q,x)-{\rm d}(q,y),\qquad x\in V.
\]
Since ${\rm d}(q,x)\ge\varepsilon/2$ on $V$, the pairs $(q,x)$
stay in a compact set away from the diagonal. Within the strongly convex normal neighborhood,
the distance function is smooth off the diagonal.
Hence ${\rm d}(q,\cdot)$ has a uniform upper Hessian bound
in local coordinates on $V\subset\partial M$.
Thus, in these coordinates, whenever $y\pm h\in V$,
\[
 \begin{aligned}
 d_E(y+h)+d_E(y-h)-2d_E(y)
 &\le {\rm d}(q,y+h)+{\rm d}(q,y-h)-2{\rm d}(q,y)\le C_1|h|^2,
 \end{aligned}
\]
where $C_1$ is independent of $y$. This proves that
$d_E|_{\partial M}$ is locally semiconcave.

Since $d_E$ is $1$-Lipschitz on $M$, its restriction to
$\partial M$ is locally Lipschitz and hence differentiable
almost everywhere. Fix a differentiability point $y$.
For any $p\in T^{-1}(y)$, choose $q$ as above along $\gamma_p$.
The preceding distance inequality shows that
${\rm d}(q,\cdot)-d_E$ attains a local minimum at $y$ on
$\partial M$. Therefore,
\[
 \nabla_{\partial M}d_E(y)
 =\nabla_{\partial M}{\rm d}(q,\cdot)(y).
\]
By the first variation formula for length, with $q$ fixed
and the endpoint varying along $\partial M$, we have
\[
 \nabla_{\partial M}{\rm d}(q,\cdot)(y)
 =\bigl(\dot\gamma_p(d_E(y))\bigr)^\top.
\]
It follows that\[
 \bigl\langle\dot\gamma_p(d_E(y)),\nu(y)\bigr\rangle
 =\sqrt{1-\bigl|\nabla_{\partial M}d_E(y)\bigr|^2}
 \ge \epsilon,
\]
where the lower bound was established above.
Thus every minimizing geodesic from $E$ to $y$ has the same
terminal velocity and the same length $d_E(y)$. By uniqueness
for the geodesic equation with these terminal data, all such
geodesics coincide.

By \eqref{eq:first-hit-jacobian} and transversality, every
$p\in\Sigma_0$ with $J_p(\tau(p))=0$ is a critical point of a smooth
local extension of $T$. Applying Sard's theorem to finitely
many such extensions covering the compact set $\Sigma_0$,
we conclude that $T(\{p\in\Sigma_0:J_p(\tau(p))=0\})$ has zero area
in $\partial M$.

\end{proof}
The following proposition is of independent interest.
It applies to a broader class of surfaces.
\begin{prop}\label{prop:willmore-boundary-flux} Let $E\Subset\operatorname{int}M$ be a domain with smooth boundary
$\Sigma=\partial E$, and let $T$ be the map defined above.
Assume that the mean curvature $H$ of $\Sigma$ with respect to the
outward unit normal of $E$ is positive everywhere on $\Sigma$.
For almost every $y\in\partial M$, set
\[
 \rho(y):=d_E(y)+\frac{2}{H(T^{-1}(y))}.
\]

Then
\begin{equation}\label{eq:willmore-boundary-flux}
  \frac14\int_\Sigma H^2\ge \int_{\partial M}
 \rho^{-2}\sqrt{1-|\nabla_{\partial M}d_E|^2}.
\end{equation}
 In particular, if $\Sigma$ is a closed isoperimetric interface in $M$, then 
 \begin{equation}\label{eq:willmore-boundary-flux1}
  \frac14\int_\Sigma H^2\ge \int_{\partial M}
 \rho^{-2}\langle\nabla \rho,\nu\rangle.
\end{equation}
\end{prop}

\begin{proof}
By Lemma~\ref{lem:boundary-distance}, for almost every
$y\in\partial M$, the point $p=T^{-1}(y)$ is unique and satisfies
$J_p(y)>0$. The Heintze--Karcher Jacobian comparison
\cite[Corollary~3.3.2]{HK} along the corresponding minimizing
normal geodesic gives
\[
 0<J_p(y)
 \le \left(1+\frac{H(p)}{2}\,d_E(y)\right)^2.
\]
Consequently,
\[
 J_p(y)\rho(y)^{-2}
 =\frac{H(p)^2J_p(y))}
        {\bigl(2+H(p )d_E(y)\bigr)^2}
 \le \frac{H(p)^2}{4}.
\]

By \eqref{eq:first-hit-jacobian} and
\eqref{eq:boundary-distance-angle}, we have
\[
 \sqrt{1-|\nabla_{\partial M}d_E(y)|^2}\,
 \operatorname{Jac}T(p)=J_p(y).
\]
Extend $\rho^{-2}$ by zero on the exceptional set in $\partial M$.
By the area formula and the almost-everywhere uniqueness of
the preimage under $T$,
\[
 \begin{aligned}
 \int_{\partial M}
   \rho^{-2}\sqrt{1-|\nabla_{\partial M}d_E|^2}\,\dd\sigma
 &=\int_{\Sigma_0}\rho(T(p))^{-2}J_p(T(p))\,\dd\mu(p)\\
 &\le \frac14\int_{\Sigma_0}H^2
 \le \frac14\int_\Sigma H^2.
 \end{aligned}
\]
\end{proof}
Next we shall estimate $\int_{\partial M}
 \rho^{-2}\langle\nabla \rho,\nu\rangle$ from below.
We prove the following
\begin{prop}\label{cor:half-area}
If $\rho\ge1/75$ on $\partial M$, then
\[
 \int_{\partial M}
 \rho^{-2}\langle\nabla \rho,\nu\rangle\ge\frac{|\partial M|}{2}.
\]
As a consequence, 
\begin{equation*}
\frac14\int_\Sigma H^2\ge\frac{|\partial M|}{2}.
\end{equation*}
\end{prop}

We first prove the following formula.
\begin{lem}
\label{prop:boundary-divergence}

At every boundary point where $\rho$ is smooth up to
$\partial M$, one has
\begin{equation}\label{eq:boundary-divergence-identity}
 \operatorname{div}_{\partial M}\left(\frac{\nabla_{\partial M}\rho}{\left<\nabla \rho,\nu\right>}\right)
 =\frac{\Delta \rho}{\left<\nabla \rho,\nu\right>}
 -H_{\partial M}
 -\frac{\II_{\partial M}(\nabla_{\partial M}\rho,\nabla_{\partial M}\rho)}{\left<\nabla \rho,\nu\right>^2}.
\end{equation}
As a consequence, for $M$ with $Ric\ge 0$ and $\II_{\partial M}\ge g|_{T\partial M}$, we have
\begin{equation}\label{eq:boundary-divergence-estimate}
\operatorname{div}_{\partial M}\left(\frac{\nabla_{\partial M}\rho}{\left<\nabla \rho,\nu\right>}\right)\le \frac{2}{\rho\left<\nabla \rho,\nu\right>}
 -1
 -\frac{1}{\left<\nabla \rho,\nu\right>^2}.
\end{equation}
\end{lem}

\begin{proof}
 
It follows by the Gauss formula that
\begin{eqnarray*}\label{eq:boundary-distance-trace}
 &\nabla^2_{\partial M}\rho
 =
 \nabla^2 \rho
 - \II_{\partial M}\left<\nabla \rho,\nu\right>,
\\ 
 &\Delta_{\partial M}\rho
 =
 \Delta \rho-\nabla^2 \rho(\nu,\nu)
 - H_{\partial M}\left<\nabla \rho,\nu\right>.
\end{eqnarray*}

Since %$|\nabla \rho|^2=1$ and
$
 \nabla^2 \rho(\nabla \rho,\cdot)=0,
$
we have
\[
 \begin{aligned}
 \nabla^2 \rho(\nabla_{\partial M}\rho,\nabla_{\partial M}\rho)
 &=\left<\nabla \rho,\nu\right>^2\nabla^2 \rho(\nu,\nu).
 \end{aligned}
\]
Note that $\left<\nabla \rho,\nu\right>^2+|\nabla_{\partial M}\rho|^2=|\nabla \rho|^2=1$. By differentiating it along the direction $\nabla_{\partial M}\rho$, we get
\[
 \begin{aligned}\frac12\nabla_{\partial M}\rho(\left<\nabla \rho,\nu\right>^2)&=-\nabla_{\partial M}^2\rho(\nabla_{\partial M}\rho,\nabla_{\partial M}\rho)
 \\&=-\nabla^2 \rho(\nabla_{\partial M}\rho,\nabla_{\partial M}\rho)
 + \II_{\partial M}(\nabla_{\partial M}\rho,\nabla_{\partial M}\rho)\left<\nabla \rho,\nu\right>
 \\&=-\left<\nabla \rho,\nu\right>^2\nabla^2 \rho(\nu,\nu)+\II_{\partial M}(\nabla_{\partial M}\rho,\nabla_{\partial M}\rho)\left<\nabla \rho,\nu\right>.
  \end{aligned}
\]
Therefore,
\[
 \begin{aligned}
 \operatorname{div}_{\partial M}\left(\frac{\nabla_{\partial M}\rho}{\left<\nabla \rho,\nu\right>}\right)
 &=
 \frac{\Delta_{\partial M}\rho}{\left<\nabla \rho,\nu\right>}
 -\frac{\nabla_{\partial M}\rho(\left<\nabla \rho,\nu\right>)}{\left<\nabla \rho,\nu\right>^2}\\
 &=\frac{1}{\left<\nabla \rho,\nu\right>}(\Delta \rho-\nabla^2 \rho(\nu,\nu)
 - H_{\partial M}\left<\nabla \rho,\nu\right>)
 \\&\quad -\frac{1}{\left<\nabla \rho,\nu\right>^2}\left(-\left<\nabla \rho,\nu\right>\nabla^2 \rho(\nu,\nu)+\II_{\partial M}(\nabla_{\partial M}\rho,\nabla_{\partial M}\rho)\right)
 \\&=\frac{\Delta \rho}{\left<\nabla \rho,\nu\right>}-H_{\partial M}-\frac{\II_{\partial M}(\nabla_{\partial M}\rho,\nabla_{\partial M}\rho)}{\left<\nabla \rho,\nu\right>^2}.
 \end{aligned}
\]
The second assertion follows from the Laplacian comparison theorem by Heintze-Karcher 
\cite[Section~3.4.1, inequality~$(*)$]{HK}, $$\Delta \rho=\Delta d_E\le \frac{2H}{2+Hd_E}=\frac{2}{\rho}.$$
\end{proof}
Next, we prove that the formula \eqref{eq:boundary-divergence-estimate} holds in a weak sense. 
\begin{lem}
\label{lem:weak-boundary-divergence}

For every nonnegative Lipschitz function $\varphi$ on $\partial M$,
\begin{equation}\label{eq:weak-boundary-divergence}
 -\int_{\partial M}
 \left\langle\frac{\nabla_{\partial M}\rho}{\left<\nabla \rho,\nu\right>},
 \nabla_{\partial M}\varphi\right\rangle\,d\sigma
 \le\int_{\partial M}
 \varphi\left(\frac{2}{\rho\left<\nabla \rho,\nu\right>}
 -1
 -\frac{1}{\left<\nabla \rho,\nu\right>^2}\right)
 \,d\sigma
 .
\end{equation}
In particular, choose $\varphi=\varphi(\rho)$, then
\[
 \int_{\partial M}
 \varphi(\rho)\left(
 1
 +\frac{1}{\left<\nabla \rho,\nu\right>^2}-\frac{2}{\rho\left<\nabla \rho,\nu\right>}\right)- \varphi'(\rho) \left(\frac{1-\left<\nabla \rho,\nu\right>^2}{\left<\nabla \rho,\nu\right>}\right)\,\dd\sigma
 \le 0.
\]
\end{lem}

\begin{proof}
By Lemma~\ref{lem:boundary-distance}, almost every point of
$\partial M$ has a unique minimizing normal geodesic from
$\Sigma$, and its endpoint is nonfocal.
Near such an endpoint, the normal exponential map has a
smooth local inverse. Uniqueness and compactness ensure
that minimizing geodesics to nearby points lie in the same
local normal chart. Hence $\rho=d_E+2/H$ is smooth up to
$\partial M$ near almost every boundary point.
By \eqref{eq:boundary-divergence-estimate}, the following inequality holds almost everywhere:
\[
 \operatorname{div}_{\partial M}\left(\frac{\nabla_{\partial M}\rho}{\langle\nabla\rho,\nu\rangle}\right)\le\frac{2}{\rho\langle\nabla\rho,\nu\rangle}-1-\frac{1}{\langle\nabla\rho,\nu\rangle^2}.
\]

We next deal with the points at which \(\rho\) is not smooth. Fix a nonnegative smooth function $\varphi$ supported in a
boundary chart, and let $\rho_\delta$ be the local mollification
of $\rho$. By semiconcavity and the uniform bound on its first
derivatives,
\[
 \nabla_{\partial M}^2\rho_\delta\le Cg_{\partial M}
\]
near $\operatorname{supp}\varphi$, with $C$ independent of $\delta$. By Lemma~\ref{lem:boundary-distance},
\[
 |\nabla_{\partial M}\rho|^2=1-\langle\nabla\rho,\nu\rangle^2\le1-\epsilon^2.
\]
Since the metric is smooth, local mollification preserves
the preceding gradient estimate. Thus, for sufficiently small $\delta$,
\[
 |\nabla_{\partial M}\rho_\delta|^2\le1-\frac{\epsilon^2}{2}.
\]
The standard calculation gives
\[
 \begin{aligned}
 &\operatorname{div}_{\partial M}
 \left(\frac{\nabla_{\partial M}\rho_\delta}{\sqrt{1-|\nabla_{\partial M}\rho_\delta|^2}}\right)\\
 &\quad=\frac{\Delta_{\partial M}\rho_\delta}
 {\sqrt{1-|\nabla_{\partial M}\rho_\delta|^2}}+\frac{\nabla_{\partial M}^2\rho_\delta
 (\nabla_{\partial M}\rho_\delta,\nabla_{\partial M}\rho_\delta)}{(1-|\nabla_{\partial M}\rho_\delta|^2)^{3/2}
 }\le C',
 \end{aligned}
\]
where $C'$ is independent of $\delta$.

These vector fields converge to $\frac{\nabla_{\partial M}\rho} {\langle\nabla\rho,\nu\rangle}$ in $L^1_{\mathrm{loc}}$.
Their divergences also converge at every point where $\rho$
is smooth. Applying Fatou's lemma to the nonnegative functions
\[
 \varphi\left[
 C'-\operatorname{div}_{\partial M}
 \left(
 \frac{\nabla_{\partial M}\rho_\delta}
 {\sqrt{1-|\nabla_{\partial M}\rho_\delta|^2}}
 \right)
 \right]
\]
we obtain
\[
 \begin{aligned}
 &\limsup_{\delta\xrightarrow{}0}
 \int_{\partial M}\varphi\,
 \operatorname{div}_{\partial M}
 \left(
 \frac{\nabla_{\partial M}\rho_\delta}
 {\sqrt{1-|\nabla_{\partial M}\rho_\delta|^2}}
 \right)\,\dd\sigma\le
 \int_{\partial M}\varphi\,
 \operatorname{div}_{\partial M}
 \left(
 \frac{\nabla_{\partial M}\rho}
 {\langle\nabla\rho,\nu\rangle}
 \right)\,\dd\sigma.
 \end{aligned}
\]
Here the divergence on the right is evaluated on the smooth set,
which has full boundary measure.

By integration by parts and the $L^1_{\mathrm{loc}}$ convergence
of the vector fields,
\[
 \begin{aligned}
 &-\int_{\partial M}
 \left\langle
 \frac{\nabla_{\partial M}\rho}{\langle\nabla\rho,\nu\rangle},
 \nabla_{\partial M}\varphi
 \right\rangle\,\dd\sigma=
 \lim_{\delta\xrightarrow{}0}
 \int_{\partial M}\varphi\,
 \operatorname{div}_{\partial M}
 \left(
 \frac{\nabla_{\partial M}\rho_\delta}
 {\sqrt{1-|\nabla_{\partial M}\rho_\delta|^2}}
 \right)\,\dd\sigma\\
 &\qquad\le
 \int_{\partial M}\varphi\,
 \operatorname{div}_{\partial M}
 \left(
 \frac{\nabla_{\partial M}\rho}{\langle\nabla\rho,\nu\rangle}
 \right)\,\dd\sigma\le
 \int_{\partial M}\varphi
 \left(
 \frac{2}{\rho\langle\nabla\rho,\nu\rangle}
 -1-\frac{1}{\langle\nabla\rho,\nu\rangle^2}
 \right)\,\dd\sigma.
 \end{aligned}
\]
The last inequality follows from
\eqref{eq:boundary-divergence-estimate}.

A nonnegative partition of unity gives
\eqref{eq:weak-boundary-divergence} for every nonnegative
smooth function on $\partial M$. The coefficients in both
integrals are bounded. Approximation in $W^{1,1}$ by
nonnegative smooth functions therefore gives the same
inequality for nonnegative Lipschitz functions.

Finally, for a nonnegative $C^1$ function $\varphi$ of $\rho$,
the chain rule gives
\[
 \left\langle
 \frac{\nabla_{\partial M}\rho}{\langle\nabla\rho,\nu\rangle},
 \nabla_{\partial M}\bigl(\varphi(\rho)\bigr)
 \right\rangle
 =
 \varphi'(\rho)
 \frac{1-\langle\nabla\rho,\nu\rangle^2}
 {\langle\nabla\rho,\nu\rangle}.
\]
Substitution proves the last assertion.
\end{proof}

\begin{lem}
\label{lem:distance-angle}
Let
\[
 \varphi(\rho)=\frac{3}{10}+\frac{1}{150\rho^2}.
\]
Then, for every $\rho\ge1/75$ and $0<\zeta\le 1$,
\begin{equation}\label{eq:distance-angle}
 \frac{\zeta}{\rho^2}
 +\varphi(\rho)\left(1+\zeta^{-2}-\frac{2}{\zeta\rho}\right)
 -\varphi'(\rho)(\zeta^{-1}-\zeta)
 \ge\frac12.
\end{equation}
\end{lem}
\begin{proof}
Since $\varphi'(\rho)=-\frac{1}{75\rho^3}$,
 multiplying \eqref{eq:distance-angle} by
$150\zeta^2\rho^2>0$, it suffices to prove that
\[
 \Phi(\zeta,\rho)
 :=
 \left(150-\frac{2}{\rho}\right)\zeta^3
 +1+\zeta^2
 +15(3-2\zeta^2)\rho^2-90\zeta\rho
 \ge0.
\]
A direct computation gives the identity
\begin{equation}\label{eq:distance-angle-decomposition}
 \begin{aligned}
 4(3-2\zeta^2)\Phi(\zeta,\rho)
 ={}&60\bigl((3-2\zeta^2)\rho-3\zeta\bigr)^2+3(1-\zeta)(4\zeta-1)^2
   (25\zeta^2+36\zeta+4)\\
 &+\zeta^2\bigl[1+43\zeta+32\zeta(1-\zeta)\bigr]+8(3-2\zeta^2)\zeta^2
   \left(3-\frac{\zeta}{\rho}\right).
 \end{aligned}
\end{equation}
Since $0<\zeta\le1$, we have $3-2\zeta^2\ge1$,
and the first three terms on the right are nonnegative.
If $\rho\ge\zeta/3$, the last term is also nonnegative.
Thus \eqref{eq:distance-angle-decomposition} yields
$\Phi(\zeta,\rho)\ge0$ in this range.

It remains to consider the interval
 $\frac{1}{75}\le\rho\le\frac{\zeta}{3}$,
if nonempty. For fixed $\zeta$, we have
\[
 \frac{\partial^2\Phi}{\partial\rho^2}
 =
 30(3-2\zeta^2)-\frac{4\zeta^3}{\rho^3}
 \le90-108<0.
\]
Hence $\Phi$ is strictly concave in $\rho$, so it suffices
to check its nonnegativity at the two endpoints.
At $\rho=\zeta/3$, this follows from
\eqref{eq:distance-angle-decomposition}. At the other endpoint,
\[
 \Phi\left(\zeta,\frac{1}{75}\right)
 =
 \left(\zeta-\frac35\right)^2+\frac{16}{25}
 +\frac{45-30\zeta^2}{75^2}>0.
\]
Therefore $\Phi(\zeta,\rho)\ge0$ throughout the stated domain,
which proves \eqref{eq:distance-angle}.
\end{proof}

\noindent{\it Proof of Proposition \ref{cor:half-area}.}
Take $\varphi(\rho)$ as in Lemma \ref{lem:distance-angle}.
Then 
\[
 \begin{aligned}
&\qquad\int_{\partial M}\frac{\left<\nabla \rho,\nu\right>}{\rho^2}\\&\ge\int_{\partial M}
 \left[
 \frac{\left<\nabla \rho,\nu\right>}{\rho^2}
 +\varphi(\rho)\left(
 1
 +\frac{1}{\left<\nabla \rho,\nu\right>^2}-\frac{2}{\rho\left<\nabla \rho,\nu\right>}\right)- \varphi'(\rho) \left(\frac{1-\left<\nabla \rho,\nu\right>^2}{\left<\nabla \rho,\nu\right>}\right)
 \right]\ge\frac{|\partial M|}{2}.
 \end{aligned}
\]
The first inequality follows from Lemma \ref{lem:weak-boundary-divergence} and the second inequality follows from Lemma \ref{lem:distance-angle} with $\zeta=\left<\nabla \rho,\nu\right>$. 
\qed

\subsection{A lower bound for \texorpdfstring{$\rho$}{rho}}

The aim of this subsection is to show the following.
\begin{prop}
\label{lem:boundary-separation}
\begin{equation}\label{rho-lower-bound}
    \rho= d_E+\frac{2}{H}\ge\frac{1}{75} \hbox{ on }\partial M.
\end{equation}
\end{prop}

For this purpose, we prepare some lemmata.
\begin{lem}\label{lem:closed-second-variation}
Set $\alpha_*=\frac{h_M(t_0)}{h_{\mathbb B^3}(t_0)}\in(0,1]$.
For every smooth function $u$ on $\Sigma$,
\begin{equation}\label{eq:closed-rank-one}
 |\Sigma|Q(u)\ge
 \alpha_*h_{\mathbb B^3}(t_0)h_{\mathbb B^3}''(t_0)
 \left(\int_\Sigma u\,\dd\mu\right)^2.
\end{equation}
\end{lem}
\begin{proof}

If $\int_\Sigma u\,\dd\mu\ne0$, apply
Proposition~\ref{lem:upper-support} to
$u/\bigl(\int_\Sigma u\,\dd\mu\bigr)$.
Since $Q$ is quadratic, we obtain
\[
 |M|Q(u)\ge h_{\mathbb B^3}''(t_0)
 \left(\int_\Sigma u\,\dd\mu\right)^2.
\]
The same inequality holds when $\int_\Sigma u\,\dd\mu=0$ by
volume-preserving stability.
Since $|\Sigma|/|M|=h_M(t_0)=\alpha_*h_{\mathbb B^3}(t_0)$, we have
\[
 \begin{aligned}
 |\Sigma|Q(u)
 &\ge \frac{|\Sigma|}{|M|}h_{\mathbb B^3}''(t_0)
 \left(\int_\Sigma u\,\dd\mu\right)^2\\
 &=\alpha_*h_{\mathbb B^3}(t_0)h_{\mathbb B^3}''(t_0)
 \left(\int_\Sigma u\,\dd\mu\right)^2.
 \end{aligned}
\]
This proves \eqref{eq:closed-rank-one}.
By \eqref{eq:ball-profile-derivatives}, with $\lambda=\sqrt{1+k^2}$,
\[
 h_{\mathbb B^3}(t_0)h_{\mathbb B^3}''(t_0)
 =-\frac{4\lambda^2(\lambda+1)}{2\lambda+1}.
\]

\end{proof}

\begin{lem}
\label{lem:large-curvature-concentration}
 If $k\ge5$, then for every
$p\in\Sigma$,
\[
 E\subset B\left(p,\frac{5}{k}\right),
\]
where $B(p,r)$ denotes the intrinsic open ball of radius $r$ centered at
$p$ in $M$.
\end{lem}

\begin{proof}
Since $\Sigma$ is closed,  it follows from the definition of $Q(u)$, \eqref{eq:gauss-jacobi-bound} and \eqref{eq:closed-rank-one} that,
for every $u\in C^\infty(\Sigma)$,
\[
 \begin{aligned}
 \int_\Sigma \bigl(|\nabla_\Sigma u|^2+2K_\Sigma u^2\bigr)\,\dd\mu
 &=Q(u)+\int_\Sigma
 \bigl(2K_\Sigma+|A_\Sigma|^2+\Ric_M(N,N)\bigr)u^2\,\dd\mu\\
 &\ge  \frac{\alpha_*h_{\mathbb B^3}(t_0)h_{\mathbb B^3}''(t_0)}
 {|\Sigma|}
 \left(\int_\Sigma u\,\dd\mu\right)^2+4k^2\int_\Sigma u^2\,\dd\mu\\&
 \ge(4k^2+h_{\mathbb B^3}(t_0)h_{\mathbb B^3}''(t_0))\int_\Sigma u^2\,\dd\mu.
 \end{aligned}
\]
In the last inequality, we used   the Cauchy--Schwarz inequality, the fact $\alpha_*\le1$ and $h_{\mathbb B^3}(t_0)h_{\mathbb B^3}''(t_0)<0$.
Thus, we have
\[
 \begin{aligned}
 \lambda_1(-\Delta_\Sigma+2K_\Sigma)
 &\ge 4k^2+h_{\mathbb B^3}(t_0)h_{\mathbb B^3}''(t_0)=4k^2-\frac{4\lambda^2(\lambda+1)}{2\lambda+1}\\
 &=2k^2-\left(\lambda+\frac32+\frac1{4\lambda+2}\right)>2k^2-(k+3)>\frac32k^2.
 \end{aligned}
\]
In the last inequality, we used $\lambda=\sqrt{1+k^2}<1+k$ and $k\ge5$.

By Proposition~\ref{lem:closed-contact-data}, $\Sigma$ is connected.
By Lemma~\ref{lem:geometry-three}, $M$ is orientable, and hence
$\Sigma=\partial E$ is orientable. Applying the spectral
Bonnet--Myers theorem by Xu \cite[Theorem~1.4]{Xu} with $\beta=2$, we get
\[
 \operatorname{diam}_\Sigma(\Sigma)
 \le \frac{4\pi}{\sqrt{7\lambda_1(-\Delta_\Sigma+2K_\Sigma)}}
 < \frac{4\pi}{k\sqrt{21/2}}
 < \frac4k,
\]
where $\operatorname{diam}_\Sigma$ is the intrinsic diameter on $\Sigma$.

On the other hand, since $\Sigma$ has mean curvature $H=2k$, Li's inradius estimate
\cite[Theorem~1.1]{Li} gives
\[
 {\rm d}(x,\Sigma)\le\frac1k
 \qquad (x\in E).
\]
Fix $p\in\Sigma$. For any $x\in E$, choose $q\in\Sigma$ such that
${\rm d}(x,q)={\rm d}(x,\Sigma)$. Then
\[
 {\rm d}(x,p)\le {\rm d}(x,q)+{\rm d}(q,p)
 \le {\rm d}(x,q)+d_\Sigma(q,p)
 <\frac1k+\frac4k=\frac5k.
\]
This proves that $E\subset B(p,5/k)$.
\end{proof}

For $k\ge5$, we next estimate the volume of the outer
neighborhoods of $E$. The Heintze--Karcher Jacobian comparison
gives an upper bound for this volume. For sufficiently small
neighborhood radii, the global contact condition for the
isoperimetric profiles yields an estimate for the difference
between the actual volume and this upper bound.

\begin{lem}
\label{lem:tube-volume-error}
Assume that $k\ge 5$. For $R>1/k$, set
\[
 V(R)=\bigl|\{x\in M:d_E(x)<R-1/k\}\bigr|,
 \qquad V(1/k)=|E|,
\]
and
\[
 U(R)=|E|+\frac{k^2|\Sigma|}{3}\bigl(R^3-k^{-3}\bigr).
\]
Then for $\frac1k<R\le\frac15$,
\begin{equation}\label{eq:tube-volume-error}
 0\le U(R)-V(R)\le \frac{k^2|\Sigma|}{4}R^4.\end{equation}
\end{lem}
\begin{proof}

We first prove that $V(R)\le U(R)$. By strict convexity of
$\partial M$, minimizing geodesics from $E$ to interior points
remain in $\operatorname{int}M$ and leave $\Sigma$ in the
outward normal direction. The Heintze--Karcher Jacobian comparison
\cite[Corollary~3.3.2]{HK} and the coarea formula therefore give
\[
 \begin{aligned}
 V(R)
 &\le|E|+ |\Sigma|\int_0^{R-1/k}(1+ks)^2\,\dd s\\
 &=|E|+\frac{k^2|\Sigma|}{3}\bigl(R^3-k^{-3}\bigr)
 =U(R).
 \end{aligned}
\]

By Proposition~\ref{lem:closed-contact-data} and
Proposition~\ref{prop:ball-model}, the model region corresponding
to $t_0$ is $E_k$. It is contained in the auxiliary ball of
radius $1/k$, so $t_0=|E_k|/|\mathbb B^3|\le k^{-3}$.
Using $V(R)\le U(R)$, \eqref{eq:closed-willmore-volume-bound},
and $\alpha_*=\frac{h_M(t_0)}{h_{\mathbb B^3}(t_0)}\le1$, we obtain
\[
 \begin{aligned}
 t(R):=\frac{V(R)}{|M|}
 &\le \frac{U(R)}{|M|}
 \le t_0+\frac12\bigl(R^3-k^{-3}\bigr)\\
 &\le \frac{R^3+k^{-3}}{2}\le R^3<\frac12
 \end{aligned}
 \qquad \left(\frac1k\le R\le\frac15\right).
\]
The coarea formula gives the absolute continuity of $t$. By the
definition of the relative isoperimetric profile and
\eqref{eq:closed-profile-lower-bound}, for almost every $R$ we have
\[
 t'(R)\ge h_M(t(R))
 \ge h_{\mathbb B^3}(t(R))-(1-\alpha_*)h_{\mathbb B^3}(t_0).
\]

Let
\[
 t_{\mathrm{m}}(R)
 =\frac{3}{4\pi}V_0\bigl(\sqrt{1+R^{-2}}\bigr)
\]
be the model volume fraction for an auxiliary sphere of radius $R$.
Then $t_{\mathrm{m}}(1/k)=t_0$. The model formulas in
\eqref{eq:ball-volume-area} and \eqref{eq:ball-profile-derivatives}
give
\[
 \begin{aligned}
 h_{\mathbb B^3}(t_{\mathrm{m}}(R))
 &=\frac32 R^2\left(1-\frac{R}{\sqrt{1+R^2}}\right),\\
 t_{\mathrm{m}}'(R)
 &=h_{\mathbb B^3}(t_{\mathrm{m}}(R))
 \left(1-\frac{R}{2\sqrt{1+R^2}}-\frac{R^2}{2(1+R^2)}\right)
 \le h_{\mathbb B^3}(t_{\mathrm{m}}(R)).
 \end{aligned}
\]
Set $\bar t(R)=(1-\alpha_*)t_0+\alpha_*t_{\mathrm{m}}(R)$.
By concavity of $h_{\mathbb B^3}$,
\[
 \bar t'(R)
 \le \alpha_*h_{\mathbb B^3}(t_{\mathrm{m}}(R))
 \le h_{\mathbb B^3}(\bar t(R))-(1-\alpha_*)h_{\mathbb B^3}(t_0).
\]
Both $\bar t$ and $t$ take values in $[t_0,1/2)$, on which
$h_{\mathbb B^3}$ is Lipschitz. Since $\bar t(1/k)=t(1/k)=t_0$,
scalar comparison gives $t(R)\ge \bar t(R)$.

Using the monotonicity of $h_{\mathbb B^3}$ on $(0,1/2)$ and
then its concavity at
$\bar t(R)=(1-\alpha_*)t_0+\alpha_*t_{\mathrm{m}}(R)$, we obtain
for almost every $R$
\[
 \begin{aligned}
 \frac{V'(R)}{|M|}&=t'(R)
 \ge h_{\mathbb B^3}(t(R))-(1-\alpha_*)h_{\mathbb B^3}(t_0)\\
 &\ge h_{\mathbb B^3}(\bar t(R))-(1-\alpha_*)h_{\mathbb B^3}(t_0)\ge \alpha_*h_{\mathbb B^3}(t_{\mathrm{m}}(R)).
 \end{aligned}
\]
Substituting the model formula and using
\eqref{eq:closed-willmore-volume-bound}
gives
\[
 \begin{aligned}
 V'(R)
 &\ge \frac32\alpha_*|M|R^2
       \left(1-\frac{R}{\sqrt{1+R^2}}\right)\ge \frac32\alpha_*|M|R^2(1-R)\ge k^2|\Sigma|R^2(1-R).
 \end{aligned}
\]
Finally, since $U'(R)=k^2|\Sigma|R^2$ and $U(1/k)=V(1/k)$,
\[
 \begin{aligned}
 U(R)-V(R)
 &=\int_{1/k}^R\bigl(U'(r)-V'(r)\bigr)\,\dd r\le k^2|\Sigma|\int_{1/k}^R r^3\,\dd r\\
 &=\frac{k^2|\Sigma|}{4}\bigl(R^4-k^{-4}\bigr)
 \le\frac{k^2|\Sigma|}{4}R^4.
 \end{aligned}
\]
\end{proof}
To proceed further, we construct the metric double $\widehat{M}=M^{+}\cup_{\partial M}M^{-}$, where $M^{\pm}$ are two copies of $M$ glued along $\partial M$. We regard $M^{+}$ and $E^{+}$ as $M$ and $E$ themselves, and write $M^{-}$ and $E^{-}$ for the additional copies of $M$ and $E$. 
Under the natural identification of $M^+$ with $M$,
\begin{equation}\label{eq:double-distance-identity}
 d_{\widehat M}(E^+,x)={\rm d}(E,x)
 \qquad (x\in M^+).
\end{equation}
\begin{lem}
\label{lem:double-tube-comparison}
Let $U$ be the function defined in Lemma~\ref{lem:tube-volume-error}.
Then, for every $L>0$,
\begin{equation}\label{eq:double-tube-upper-bound}
 \bigl|\{x\in\widehat M:d_{\widehat M}(E^+,x)<L\}\bigr|_{\widehat M}
 \le U\left(\frac1k+L\right),
\end{equation}
where $|\cdot|_{\widehat M}$ denotes volume in the doubled metric.

\end{lem}

\begin{proof}
Let $\widehat g$ be the continuous metric on $\widehat M$.
The boundary of $M$ is connected by Lemma~\ref{lem:geometry-three},
and the second fundamental forms of the two copies sum to
$2\II\ge0$ along the seam. By the gluing and smoothing theorem
\cite[Theorems~3.4--3.5]{Ketterer}, there exist smooth metrics
$g_j$ on $\widehat M$ that converge uniformly to $\widehat g$,
agree with $\widehat g$ outside shrinking neighborhoods of the
seam, and satisfy
\[
 \Ric_{g_j}\ge-\eta_jg_j,
 \qquad \eta_j>0,\qquad \eta_j\to0.
\]
Since $E^+\Subset\operatorname{int}M^+$, for all sufficiently
large $j$ the metric $g_j$ agrees with $\widehat g$ on a
neighborhood of $\overline{E^+}$. In particular, the volume of
$E^+$, the area of $\partial E^+$, and its outward mean curvature
in $g_j$ are $|E|$, $|\Sigma|$, and $2k$, respectively.

Set $\kappa_j=\sqrt{\eta_j/2}$. Applying the Heintze--Karcher
Jacobian comparison \cite[Corollary~3.3.2]{HK} to the outward
minimizing normal geodesics from $\partial E^+$, and integrating
as in the proof of Lemma~\ref{lem:tube-volume-error}, we obtain
\[
 \bigl|\{x\in\widehat M:d_{g_j}(E^+,x)<L'\}\bigr|_{g_j}
 \le |E|+|\Sigma|\int_0^{L'}
 \left(\cosh(\kappa_j s)
       +\frac{k}{\kappa_j}\sinh(\kappa_j s)\right)^2\,\dd s
\]
for every $L'>0$.

Fix $L'>L$. The uniform convergence of the metrics implies
uniform convergence of the distances on the compact manifold
$\widehat M$. Thus, for all sufficiently large $j$,
\[
 \{x\in\widehat M:d_{\widehat M}(E^+,x)<L\}
 \subseteq
 \{x\in\widehat M:d_{g_j}(E^+,x)<L'\}.
\]
The volume densities converge uniformly, and the expression
in parentheses in the integral converges uniformly to $1+ks$
on $[0,L']$. Letting $j\to\infty$ and then $L'\downarrow L$
gives
\[
 \bigl|\{x\in\widehat M:d_{\widehat M}(E^+,x)<L\}\bigr|_{\widehat M}
 \le |E|+|\Sigma|\int_0^L(1+ks)^2\,\dd s
 =U\left(\frac1k+L\right).
\]
\end{proof}

Now we are ready to prove Proposition \ref{lem:boundary-separation}.

\noindent{\it Proof of Proposition \ref{lem:boundary-separation}.}

If $k=\frac{H}{2}\le75$, then \eqref{rho-lower-bound} holds. We now consider the case $k>75$.

Set $d={\rm d}(E,\partial M)$ and $\rho_{\rm min}=\min_{\partial M}\rho=d+1/k$. 
Suppose that
$\rho_{\rm min}\le1/75$. Choose $p\in\Sigma$ such that
${\rm d}(p,\partial M)=d$. Joining a shortest path from $p^+$
to the seam with its reflected copy gives a path in $\widehat M$
from $p^+$ to $p^-$ of length $2d$.

Let $E^-$ be the copy of $E$ in $M^-$ and set
\[
 T^-=\{x\in M^-:d_{M^-}(E^-,x)<9\rho_{\rm min}\},
\]
where $d_{M^-}$ is the intrinsic distance on $M^-$. For any
$x\in T^-$, choose $q^-\in E^-$ with $d_{M^-}(q^-,x)<9\rho_{\rm min}$.
By Lemma~\ref{lem:large-curvature-concentration},
$d_{M^-}(p^-,q^-)<5/k$. Since $p^+\in\overline{E^+}$,
the triangle inequality gives
\[
 \begin{aligned}
 d_{\widehat M}(E^+,x)
 &\le d_{\widehat M}(p^+,p^-)
    +d_{M^-}(p^-,q^-)+d_{M^-}(q^-,x)\\
 &<2d+\frac5k+9\rho_{\rm min}=11\rho_{\rm min}+\frac3k.
 \end{aligned}
\]
Set
\[
 R=11\rho_{\rm min}+\frac4k,\qquad r=9\rho_{\rm min}+\frac1k,
\]
\[
 \widehat T=\{x\in\widehat M:d_{\widehat M}(E^+,x)<R-1/k\}.
\]
Then $T^-\subset\widehat T\cap M^-$. By
\eqref{eq:double-distance-identity},
$\widehat T\cap M^+$ has volume $V(R)$. Also, $T^-$ has
volume $V(r)$ by the definition of $V$. Thus \eqref{eq:double-tube-upper-bound} gives
\begin{equation}\label{VVU}
 V(R)+V(r)\le|\widehat T|_{\widehat M}\le U(R).
\end{equation}

\begin{figure}[htbp]
 \centering
 \includegraphics[width=0.5\textwidth]
 {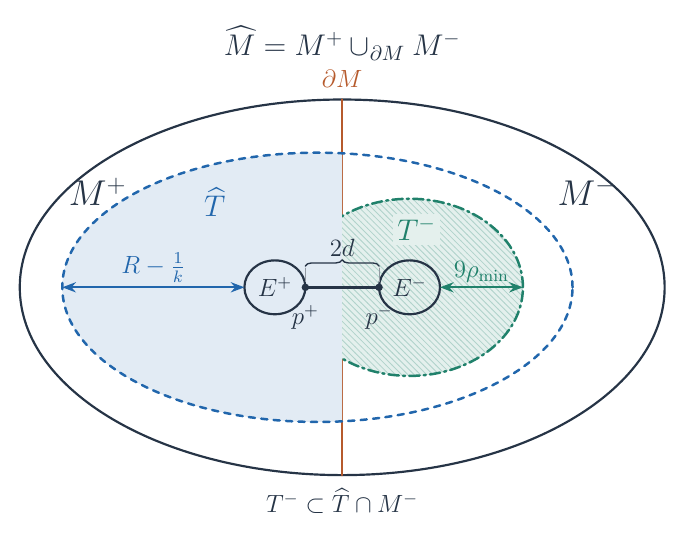}
 \caption{Schematic illustration of the neighborhoods in the metric double.
The blue dashed curve encloses $\widehat T$, and the blue shaded region
is $\widehat T\cap M^+$, of volume $V(R)$.
The green dash-dotted curve and the seam bound the hatched region $T^-$,
of volume $V(r)$.
The path joining $p^+$ to $p^-$ has length $2d$.}
 \label{fig:double-boundary-separation}
\end{figure}

The configuration is illustrated in
Figure~\ref{fig:double-boundary-separation}.

Applying \eqref{eq:tube-volume-error} at $R$ and $r$, using \eqref{VVU} and   the definition of $U(r)$, we obtain
\begin{equation}\label{VVU2}
\frac{k^2|\Sigma|}{3}(r^3-k^{-3})-  \frac{k^2|\Sigma|}{4} r^4\le U(r)-\frac{k^2|\Sigma|}{4}r^4
 \le V(r)
 \le U(R)-V(R)
 \le\frac{k^2|\Sigma|}{4}R^4.
\end{equation}
Since $1/k\le\rho_{\rm min}\le1/75$, we have
\[
 \frac1k\le R\le15\rho_{\rm min}\le\frac15,\qquad
 \frac1k\le r\le10\rho_{\rm min}<\frac15.
\]
Also one sees that $r^3-k^{-3}\ge(9\rho_{\rm min})^3$. It follows from \eqref{VVU2} that
\[
\frac{9^3}{3}\rho_{\rm min}^3
 \le \frac{r^3-k^{-3}}{3} \le \frac{R^4+r^4}{4}
 \le \frac{15^4+10^4}{4}\,\rho_{\rm min}^4.
\]
This contradicts $\rho_{\rm min}\le1/75$. 
We conclude that $\rho_{\rm min}>1/75$ in the case $k>75$. The proof is completed.
\qed

\begin{proof}[Proof of Proposition~\ref{prop:closed-contact-exclusion}]
It follows by contradiction argument from \eqref{rho-lower-bound}, Propositions \ref{cor:half-area} and \ref{lem:closed-contact-bounds}.
\end{proof}

\section{Proof of the main theorem}\label{sec:main-proof}

\begin{proof}[Proof of Theorem~\ref{thm:main}]

Both profiles $h_M$ and $h_{\mathbb{B}^3}$ are continuous on $[0,1]$,
symmetric about $1/2$, and vanish at the endpoints. If
$h_M-h_{\mathbb{B}^3}$ attains its minimum at $0$ or $1$, then
\[
 h_M\ge h_{\mathbb{B}^3}.
\]

Next, suppose that $h_M-h_{\mathbb{B}^3}$ attains its minimum at some
$t_0\in(0,1)$. By symmetry, we may assume that $0<t_0\le1/2$.
In particular,
\[
 h_M(t_0)\le h_{\mathbb{B}^3}(t_0).
\]
Choose $k\ge0$ such that
\[
 V_0(\lambda)=\frac{4\pi}{3}t_0,
 \qquad \lambda=\sqrt{1+k^2}.
\]
Let $E$ be an isoperimetric region with $|E|=t_0|M|$, and let
$\Sigma$ be its relative interface.

For $u$ satisfying
 $\int_\Sigma u\,\dd\mu=1,$
let $\widehat h_M$ be the corresponding upper support given by
Proposition~\ref{lem:upper-support}. Near $t_0$,
\[
 \begin{aligned}
 \widehat h_M(t)-h_{\mathbb{B}^3}(t)
 &\ge h_M(t)-h_{\mathbb{B}^3}(t)\ge h_M(t_0)-h_{\mathbb{B}^3}(t_0)=\widehat h_M(t_0)-h_{\mathbb{B}^3}(t_0).
 \end{aligned}
\]
Thus $\widehat h_M-h_{\mathbb{B}^3}$ has a local minimum at $t_0$.
Its first derivative vanishes there, so the mean curvature of
$\Sigma$, with respect to the normal pointing out of $E$, satisfies
\[
 H=\widehat h_M'(t_0)=h_{\mathbb{B}^3}'(t_0)=2k.
\]
The second derivative gives
\begin{equation}\label{eq:main-support-bound}
 |M|Q_\Sigma(u)\ge h_{\mathbb{B}^3}''(t_0).
\end{equation}

By Proposition~\ref{prop:closed-contact-exclusion},
$\Sigma$ meets $\partial M$, and hence is connected
by Proposition~\ref{prop:regularity}.
Proposition~\ref{prop:surface-estimate} and the model identity in
Proposition~\ref{prop:ball-model} give
\begin{equation}\label{eq:main-surface-bound}
 \inf_{\substack{
                 \int_\Sigma u\,\dd\mu=1}}
 |\Sigma|Q_\Sigma(u)
 \le
 h_{\mathbb{B}^3}(t_0)h_{\mathbb{B}^3}''(t_0).
\end{equation}

Since $|\Sigma|=|M|h_M(t_0)$, equations
\eqref{eq:main-support-bound}--\eqref{eq:main-surface-bound} yield
\begin{equation}\label{eq:main-comparison-chain}
 \begin{aligned}
 h_{\mathbb{B}^3}''(t_0)
 &\le |M|\inf_{\int_\Sigma u\,\dd\mu=1}Q_\Sigma(u)\le\frac{h_{\mathbb{B}^3}(t_0)h_{\mathbb{B}^3}''(t_0)}
 {h_M(t_0)}\le h_{\mathbb{B}^3}''(t_0).
 \end{aligned}
\end{equation}
Here the infimum is over smooth normalized functions. The last
inequality uses $h_M(t_0)\le h_{\mathbb{B}^3}(t_0)$
and $h_{\mathbb{B}^3}''(t_0)<0$. Hence all inequalities in
\eqref{eq:main-comparison-chain} are equalities. In particular,
\[
 h_M(t_0)=h_{\mathbb{B}^3}(t_0).
\]
Since $t_0$ is a minimum point of $h_M-h_{\mathbb{B}^3}$, we conclude
that
\[
 h_M(t)\ge h_{\mathbb{B}^3}(t),\qquad 0\le t\le1.
\]

We now consider rigidity. Suppose that
\[
 h_M(t_0)=h_{\mathbb{B}^3}(t_0)
\]
for some $t_0\in(0,1)$. By symmetry, assume that $t_0\le1/2$.
The comparison just proved shows that $t_0$ is a minimum point of
$h_M-h_{\mathbb{B}^3}$, so the preceding argument applies. In particular,
$\Sigma$ is connected and has nonempty boundary. Moreover,
\begin{equation}\label{eq:main-equality-support}
 |\Sigma|Q_\Sigma(u)\ge
 h_{\mathbb{B}^3}(t_0)h_{\mathbb{B}^3}''(t_0)
 \qquad\text{whenever }\int_\Sigma u\,\dd\mu=1.
\end{equation}

The strict estimates in the proof of
Proposition~\ref{prop:surface-estimate} imply
\begin{equation}\label{eq:main-equality-ratio}
 \frac{|\partial\Sigma|}{|\Sigma|}=\lambda+1.
\end{equation}
At this ratio, take the model affine test function
\[
 u(x)=\frac1{|\Sigma|}\left[
 1+\frac{2Y(x)/|\Sigma|-1}{2\lambda+1}\right].
\]
Combining \eqref{eq:main-equality-support} and Lemma~\ref{lem:transplant}, we obtain equality in \eqref{eq:transplant-curvature} and in boundary estimates. Since the coefficients of the curvature terms in
\eqref{eq:transplant-curvature} are positive almost everywhere,
we obtain

\begin{equation}\label{eq:main-equality-curvatures}
 |A_\Sigma|^2+\Ric_M(N,N)=2k^2,\qquad
 K_\Sigma=k^2,\qquad k_g=1.
\end{equation}

Applying the Gauss--Bonnet theorem to $\Sigma$, and using
\eqref{eq:main-equality-ratio}--\eqref{eq:main-equality-curvatures},
we obtain
\[
 2\pi\chi(\Sigma)
 =k^2|\Sigma|+|\partial\Sigma|
 =\lambda(\lambda+1)|\Sigma|>0.
\]
Since $M$ is orientable and $\Sigma$ is two-sided, $\Sigma$ is
orientable. It is connected and has nonempty boundary, so
$\chi(\Sigma)>0$ implies that it is a disk. Consequently,
\[
 |\Sigma|=\frac{2\pi}{\lambda(\lambda+1)}=A_0(\lambda).
\]
It follows that
\[
 \frac{A_0(\lambda)}{|M|}
 =\frac{|\Sigma|}{|M|}
 =h_M(t_0)
 =h_{\mathbb{B}^3}(t_0)
 =\frac{A_0(\lambda)}{4\pi/3},
\]
and hence
\[
 |M|=\frac{4\pi}{3}.
\]
By the rigidity statement in Lemma~\ref{lem:geometry-three}, $M$ is
isometric to the Euclidean unit ball.

Conversely, the Euclidean unit ball attains equality for every volume
fraction. This completes the proof.
\end{proof}

\appendix
\section{Closed interior isoperimetric interfaces}
\label{app:interior-interface}
\label{app:closed-interfaces}

We construct examples showing that isoperimetric interfaces
may lie entirely in the interior, even under positive sectional
curvature and uniform boundary convexity.

\begin{prop}\label{prop:closed-interface-example}
For $L>0$, let $M_L$ be the closed three-ball obtained from
$[0,L]\times\mathbb S^2$ by collapsing
$\{0\}\times\mathbb S^2$ to a point. Equip $M_L$ with
\[
 g_L=\dd r^2+\tanh^2r\,g_{\mathbb S^2},
 \qquad
 \widetilde g_L=\kappa_L^2g_L,
 \qquad
 \kappa_L=\frac{2}{\sinh(2L)},
\]
where $g_{\mathbb S^2}$ is the standard unit sphere metric.
Then
\[
 \Sec_{\widetilde g_L}>0,\qquad
 \II_{\widetilde g_L}
 =\widetilde g_L|_{T\partial M_L}.
\]
For all sufficiently large $L$, the relative interface of
every half-volume isoperimetric region in
$(M_L,\widetilde g_L)$ is a smooth closed surface contained
in $\operatorname{int}M_L$.
\end{prop}

To exclude half-volume isoperimetric interfaces meeting
the boundary, we use the following local area lower bound.

\begin{lem}
\label{lem:local-area-lower-bound}
Let $(N^3,g)$ be a complete Riemannian manifold satisfying
\[
 \Sec_N\le S_0,\qquad
 \operatorname{inj}(N)\ge i_0>0.
\]
Here $\operatorname{inj}(N)$ denotes the injectivity radius of $N$. Then for every $H_0\ge0$, there exists
$\varepsilon>0$, depending on $S_0,i_0,H_0$ such that every
smooth compact embedded surface $\Sigma\subset N$, whose mean curvature satisfies
$|H|\le H_0$, satisfies
\[
 |\Sigma\cap B_r(p)|\ge3r^2
\]
whenever
\[
 p\in\operatorname{int}\Sigma,\qquad
 0<r<\min\{\varepsilon,d(p,\partial\Sigma)\}.
\]
If $\partial\Sigma=\varnothing$ then $d(p,\partial\Sigma)$ is understood to be $+\infty$.
\end{lem}

\begin{proof}
By \cite[Proposition~2.7]{MeeksPerez}, the intrinsic balls
satisfy
\[
 |B_r^\Sigma(p)|\ge3r^2
\]
for $r<\min\{\varepsilon,d_\Sigma(p,\partial\Sigma)\}$.
The conclusion follows from
\[
 d(p,\partial\Sigma)\le d_\Sigma(p,\partial\Sigma),
 \qquad
 B_r^\Sigma(p)\subset\Sigma\cap B_r(p).
\]
\end{proof}

\begin{proof}[Proof of Proposition~\ref{prop:closed-interface-example}]
We first work with $g_L$.

The function $f(r)=\tanh r$ has a smooth odd extension
near $0$, with $f'(0)=1$, so the metric smoothly at $\{0\}\times\mathbb S^2$. Its radial and tangential sectional
curvatures are
\[
 \Sec_{g_L}(\partial_r,\partial_\theta)=-\frac{f''}{f}=\frac{2}{\cosh^2r}>0,
 \qquad
 \Sec_{g_L}(\partial_\theta,\partial_\varphi)
 =\frac{1-(f')^2}{f^2}
 =1+\frac{1}{\cosh^2r}>0.
\]
Both extend to the value $2$ at the center.
At $\partial M_L= \{L\}\times\mathbb S^2$, the second fundamental form satisfies
\[
 \II_{g_L}
 =\frac{f'(L)}{f(L)}g_L|_{T\partial M_L}
 =\kappa_Lg_L|_{T\partial M_L}.
\]
In particular, $\Ric_{g_L}>0$ and the boundary is
strictly convex.

Let $E_L$ be isoperimetric region with
\[
 |E_L|=\frac{|M_L|}{2},
\]
and let $\Sigma_L$ be its relative interface.

For $B_\rho=\{r<\rho\}$, we have
\[
 |B_\rho|=4\pi(\rho-\tanh\rho),
 \qquad
 |\partial B_\rho|=4\pi\tanh^2\rho.
\]
Take $\rho_L\in(0,L)$ make $B_{\rho_L}$ half the volume of $M_L$, that is
\[
 \rho_L-\tanh\rho_L
 =\frac{L-\tanh L}{2}.
\]
Using it as a competitor gives
\begin{equation}\label{eq:appendix-area-bound}
 |\Sigma_L|\le4\pi\tanh^2\rho_L<4\pi.
\end{equation}
Moreover,
\begin{equation}\label{eq:appendix-radial-bound}
 \rho_L
 =\frac{L-\tanh L}{2}+\tanh\rho_L
 \le\frac L2+1.
\end{equation}

Let $H_L$ be the constant mean curvature of $\Sigma_L$. Set
\[
 I_L=I_{(M_L,g_L)},\qquad
 v_L=\frac{|M_L|}{2}.
\]
Since $\Ric_{g_L}\ge0$ and $\partial M_L$ is convex,
$I_L$ is concave by \cite[Theorem~3.5]{BayleRosales}.
Although $I_L$ need not be differentiable,
Proposition~\ref{lem:upper-support} provides a smooth upper
support at $v_L$ with derivative $H_L$. Together with
the concavity of $I_L$, this yields
\[
 I_L(v)\le I_L(v_L)+H_L(v-v_L),
 \qquad 0\le v\le |M_L|.
\]
At $v=0$ and $v=|M_L|$, we obtain
\begin{equation}\label{eq:appendix-mean-curvature-bound}
 |H_L|
 \le\frac{I_L(v_L)}{v_L}
 =\frac{2|\Sigma_L|}{|M_L|}
 \le\frac{2}{L-\tanh L}.
\end{equation}
Thus $|H_L|\le1$ for all sufficiently large $L$.

Suppose that $\partial\Sigma_L\ne\varnothing$.
By Proposition~\ref{prop:regularity}, $\Sigma_L$ is connected.
Set
\[
 m_L=\min_{\Sigma_L}r.
\]
The region $\{r<m_L\}$ is connect and disjoint from$\Sigma_L$, so it lies entirely in either $E_L$ or $M_L\setminus E_L$.
Since both phases have volume $|M_L|/2$,
\[
 |\{r<m_L\}|\le\frac{|M_L|}{2}.
\]
The volume formula for $B_\rho$ therefore gives $m_L\le\rho_L$.
Since $\Sigma_L$ also meets $r=L$, connectedness shows
that it meets every radial level between $\rho_L$ and $L$.

Consider the complete manifold
\[
 N=\bigl(\mathbb R^3,\,
         \dd r^2+\tanh^2r\,g_{\mathbb S^2}\bigr).
\]
$(M_L,g_L)$ is the domain $\{r\le L\}$ in $N$ and we have 
\[
 \Sec_N\le2,\qquad \operatorname{inj}(N)\ge i_0>0,
\]
By Lemma~\ref{lem:local-area-lower-bound} and
\eqref{eq:appendix-mean-curvature-bound}, there exist
$\varepsilon\in(0,1/4)$ and $c>0$, independent of $L$,
such that
\begin{equation}\label{eq:appendix-local-area}
 |\Sigma_L\cap B_\varepsilon(p)|\ge c
\end{equation}
whenever $d_N(p,\partial\Sigma_L)\ge1$,
for all sufficiently large $L$.

By \eqref{eq:appendix-radial-bound}, $\Sigma_L$ meets
every radial level in $[L/2+2,L-2].$

Select points on $\Sigma_L$ at successive radial levels
one unit apart within this interval. Since these levels lie
below $L-2$ and $\partial\Sigma_L\subset\{r=L\}$, the
$1$-Lipschitz property of $r$ gives a distance of at least $2$
from each selected point to $\partial\Sigma_L$, and at least
$1$ between any two selected points. Their ambient
$\varepsilon$-balls are therefore pairwise disjoint.

As $L\to\infty$, there will be arbitrarily many $\varepsilon$-balls
while each contributes at least $c$ to the area by
\eqref{eq:appendix-local-area}.
For sufficiently large $L$, this contradicts
\eqref{eq:appendix-area-bound}.
Therefore every half-volume isoperimetric interface satisfies
\[
 \partial\Sigma_L=\varnothing
\]
for all sufficiently large $L$.
Boundary regularity then implies that $\Sigma_L$ is a
smooth closed surface contained in $\operatorname{int}M_L$.

Finally, under the constant rescaling
\[
 \widetilde g_L=\kappa_L^2g_L,
\]
sectional curvature remains positive and
\[
 \II_{\widetilde g_L}
 =\kappa_L\II_{g_L}
 =\widetilde g_L|_{T\partial M_L}.
\]
Volumes and areas are multiplied by $\kappa_L^3$ and
$\kappa_L^2$, respectively.
Hence isoperimetric regions at each fixed volume fraction
are unchanged, and the conclusion follows.
\end{proof}

\end{document}